\documentclass[twoside]{article}
\usepackage[utf8]{inputenc}
\usepackage{amssymb}
\usepackage{amsfonts}
\usepackage{amsmath}
\usepackage{amsthm}
\usepackage{graphicx}
\usepackage{tabularx}
\usepackage{makecell}
\usepackage{xcolor}
\usepackage{fancyhdr}
\usepackage{tikz}
\usetikzlibrary{arrows.meta,decorations.markings}
\usetikzlibrary{arrows.meta}
\providecolor{acc}{RGB}{31,95,168}
\providecolor{warm}{RGB}{225,150,60}
\usepackage{geometry}
\usepackage[mathscr]{euscript}
\usepackage{mathtools}
\title{\vspace{-28pt}The Missing Twist: Whitney Disks for 2-Knots of Casson-Whitney Number One}
\author{John Dukes}
\date{}

\newcommand{\ra}{\rightarrow}

\newcommand{\real}{\mathbb{R}}

\newcommand{\integer}{\mathbb{Z}}

\newcommand{\immer}{\looparrowright}
\usepackage{float}  
\usepackage[bottom]{footmisc} 
\theoremstyle{plain}
\newtheorem{theorem}{Theorem}
\newtheorem{lemma}{Lemma}[section]
\newtheorem{corollary}[lemma]{Corollary}
\theoremstyle{definition}
\newtheorem*{definition}{Definition}
\theoremstyle{remark}
\newtheorem{remark}[lemma]{Remark}

\begin{document}
\maketitle

\begin{abstract}
We repair the proof of the theorem of Joseph–Klug–Ruppik–Schwartz that every smooth 2-knot with Casson-Whitney number one has stabilization number one. The repair combines their accessory half twist with a squared Dehn twist on the four-marked sphere, realized by the four-dimensional tube trick. We then show that every such knot admits a length one regular homotopy whose knotted and standard Whitney disks have the same boundary. Since the 2-twist spun trefoil is not ribbon, this result answers Question 2 of Joseph–Klug–Ruppik–Schwartz in the negative.
\end{abstract}

\section{Introduction}

For a smooth 2-knot $K\subset S^4$, the \emph{Casson-Whitney number} $u_{\mathrm{cw}}(K)$ is the minimum number of finger moves, equivalently Whitney moves, in a generic regular homotopy from $K$ to the unknot. The \emph{stabilization number} $u_{\mathrm{st}}(K)$ is the minimum number of oriented 1-handle stabilizations needed to turn $K$ into an unknotted surface. We use the conventions of \cite{JKRS21} and work in the smooth category throughout.

Joseph--Klug--Ruppik--Schwartz stated the following result.

\begin{theorem}[{\cite[Theorem 1.2]{JKRS21}}]\label{thm:main}
Let $K\subset S^4$ be a 2-knot. If $u_{\mathrm{cw}}(K)=1$, then $u_{\mathrm{st}}(K)=1$.
\end{theorem}

A length one regular homotopy passes through a standard immersed sphere with one positive and one negative double point. Two Whitney disks resolve this sphere to $K$ and to the unknot. If their boundaries share a Whitney arc, the regular homotopy is \emph{arc-standard}. In that case, \cite[Proposition 3.4]{JKRS21} gives a common stabilization of the two knots.

The original proof uses an accessory half twist to move a standard Whitney arc into position. The proof's final step invokes an annular homology criterion that does not correctly determine isotopy relative to all four double-point preimages. The torus double cover makes this explicit, namely that powers of the accessory half twist have too small an orbit on the lifted arcs.

We supply a second ambient motion. A neighborhood of a standard Whitney arc determines a curve with a clean zero-framed spanning disk. The tube trick then realizes the square of the Dehn twist about this curve. Together with the accessory half twist, this motion acts transitively on the required arc classes.

Naylor and Schwartz \cite{NS22} use Theorem~\ref{thm:main} to prove that a 2-knot admitting a length one regular homotopy to the unknot has standard Gluck twist. They apply this criterion to twist-roll spins of classical knots with unknotting number one and to the associated twisted doubles of Gompf's infinite-order corks. The present paper supplies the missing justification for the stabilization theorem on which these arguments rely.

The regular homotopy constructed for a ribbon 2-knot in \cite[proof of Theorem 1.4]{JKRS21} has knotted and standard Whitney disks with the same boundaries. The authors call such a regular homotopy \emph{doubly arc-standard} \cite[Remark 4.3]{JKRS21}. Our second result concerns this stronger condition.

\begin{theorem}\label{thm:upgrade}
Every length one arc-standard regular homotopy from a 2-knot $K\subset S^4$ to the unknot can be modified to a length one doubly arc-standard regular homotopy by changing only the standard Whitney disk.
\end{theorem}

The point is that once one Whitney arc is shared, its preimage is a closed arc in the source sphere. Its complement is an open disk containing no marked points other than the endpoints of the remaining arcs. Those arcs are therefore isotopic relative to their endpoints, and Lemma~\ref{lem:extension} realizes this isotopy ambiently. Combined with the arc-standard regular homotopy produced in the proof of Theorem~\ref{thm:main}, this gives the following.

\begin{corollary}\label{cor:cw1}
If $u_{\mathrm{cw}}(K)=1$, then $K$ admits a length one doubly arc-standard regular homotopy to the unknot.
\end{corollary}

\cite[Section 7, Question 2]{JKRS21} asks whether the existence of a doubly arc-standard regular homotopy to the unknot characterizes ribbon 2-knots. The 2-twist spun trefoil, $\tau^2(3_1)$, is not ribbon \cite[Example 2.1]{Jos19} and as a corollary of \cite[Theorem 4.7]{JKRS21} has Casson-Whitney number one. These observations give a negative answer to their question.

\begin{corollary}\label{cor:q2}
The existence of a doubly arc-standard regular homotopy to the unknot does not characterize ribbon 2-knots.
\end{corollary}

\medskip\noindent\textbf{Acknowledgments.} The author would like to thank Jason Joseph and Hannah Schwartz Joseph for their helpful conversations and Benjamin Ruppik for his encouraging correspondence. Additionally, the author would like to thank David Gabai for his encouragement and invaluable support. The author would also like to thank Evan Huang for helpful conversations.

\medskip\noindent\textbf{AI Statement.} The author  used ChatGPT and Claude primarily to convert hand-drawn figures into the figures presented here. The author also used these tools to assist with literature searches and to identify grammatical errors. The proofs and arguments are the author's own. The author has checked the work and takes responsibility for its contents.

\section{The gap in the original argument}\label{sec:gap}

Fix a parametrization $f\colon S^2\immer S^4$ of the standard immersed sphere $\Sigma$, with positive double-point preimages $p,p^*$ and negative double-point preimages $n,n^*$. Let $P=\{p,p^*,n,n^*\}$.

Let $V$ be the knotted Whitney disk whose Whitney move produces $K$, and let $W_0$ be the standard Whitney disk whose Whitney move produces the unknot $U$. Label their boundary preimages by
\[
f^{-1}(\partial V)=v\cup v^*,\qquad f^{-1}(\partial W_0)=w\cup w^*.
\]
Choose labels so that $w$ joins $n$ to $p$, and let $v$ be the arc incident to $n$. Its other endpoint is either $p$ or $p^*$. It is enough to find an ambient isotopy of $S^4$ whose final map preserves $\Sigma$ and carries $w$ to $v$ on the source sphere. 

\begin{figure}[H]
\centering
\resizebox{.97\linewidth}{!}{%
\begin{tikzpicture}[scale=2.6,
  wd/.style={red!85!black, dashed, line width=0.7pt},
  ws/.style={red!85!black, line width=0.7pt},
  gm/.style={green!60!black, dotted, line width=1.6pt},
  tw/.style={gray, dashed, line width=0.6pt, -{Stealth[length=5pt]}},
  ptn/.style={circle, fill=black, inner sep=1.8pt},
  ptp/.style={circle, draw=black, fill=white, inner sep=1.8pt}]
\begin{scope}
  \draw[wd] (0,0) -- (0,1) node[midway, left=2pt] {$w$};
  \draw[ws] (1,0) -- (1,1) node[midway, right=2pt] {$w^*$};
  \draw[gm] (0,1) -- (1,1) node[midway, below=1pt] {$\gamma$};
  \draw[tw] plot[smooth] coordinates {(0.050,0.940) (0.280,0.840) (0.500,0.826) (0.730,0.860) (0.910,0.930)};
  \draw[tw] plot[smooth] coordinates {(0.940,1.090) (0.730,1.170) (0.500,1.200) (0.250,1.170) (0.030,1.090)};
  \node[ptn, label=below:{$n$}] at (0,0) {};
  \node[ptn, label=below:{$n^*$}] at (1,0) {};
  \node[ptp, label=left:{$p$}] at (0,1) {};
  \node[ptp, label=right:{$p^*$}] at (1,1) {};
\end{scope}
\draw[-{Stealth[length=6pt]}, line width=0.6pt] (1.55,0.45) to[bend right=25] node[below=3pt] {$\tau$} (2.4,0.45);
\begin{scope}[shift={(2.9,0)}]
  \draw[wd] plot[smooth, tension=0.6] coordinates {(0.000,0.000) (0.005,0.450) (-0.050,0.846) (0.030,0.900) (0.500,0.915) (0.940,0.930) (1.000,1.000)};
  \draw[ws] plot[smooth, tension=0.6] coordinates {(1.000,0.000) (1.020,0.550) (1.120,0.880) (1.210,1.100) (0.950,1.220) (0.550,1.220) (0.180,1.170) (0.000,1.000)};
  \node[red!85!black] at (-0.32,0.5) {$\tau(w)$};
  \node[red!85!black] at (1.5,0.5) {$\tau(w^*)$};
  \node[ptn, label=below:{$n$}] at (0,0) {};
  \node[ptn, label=below:{$n^*$}] at (1,0) {};
  \node[ptp, label=left:{$p$}] at (0,1) {};
  \node[ptp, label={[label distance=1pt]below:{$p^*$}}] at (1,1) {};
\end{scope}
\draw[-{Stealth[length=6pt]}, line width=0.6pt] (4.85,0.45) to[bend right=25] node[below=3pt] {$\tau$} (5.7,0.45);
\begin{scope}[shift={(6.35,0)}]
  \draw[wd] plot[smooth, tension=0.6] coordinates {(0.000,0.000) (0.000,0.300) (0.070,0.571) (0.112,0.577) (0.155,0.583) (0.197,0.590) (0.239,0.596) (0.281,0.602) (0.324,0.609) (0.366,0.615) (0.408,0.621) (0.450,0.628) (0.493,0.634) (0.535,0.640) (0.577,0.647) (0.620,0.653) (0.662,0.659) (0.704,0.666) (0.746,0.672) (0.789,0.678) (0.831,0.685) (0.873,0.691) (0.915,0.697) (0.958,0.704) (1.000,0.710) (1.122,0.744) (1.215,0.824) (1.263,0.935) (1.259,1.053) (1.207,1.155) (1.118,1.223) (1.011,1.245) (0.905,1.239) (0.799,1.233) (0.693,1.227) (0.588,1.220) (0.482,1.214) (0.376,1.208) (0.270,1.201) (0.165,1.195) (0.059,1.189) (-0.035,1.179) (-0.105,1.141) (-0.150,1.080) (-0.163,1.008) (-0.145,0.940) (-0.101,0.888) (0.000,1.000)};
  \draw[ws] plot[smooth, tension=0.6] coordinates {(1.000,0.000) (1.000,0.300) (1.287,0.681) (1.391,0.837) (1.416,1.020) (1.362,1.193) (1.241,1.325) (1.077,1.390) (0.941,1.391) (0.835,1.385) (0.730,1.379) (0.624,1.372) (0.518,1.366) (0.413,1.360) (0.307,1.353) (0.201,1.347) (0.095,1.341) (-0.014,1.334) (-0.153,1.290) (-0.258,1.193) (-0.309,1.063) (-0.300,0.926) (-0.234,0.808) (-0.127,0.732) (-0.000,0.710) (0.042,0.716) (0.085,0.723) (0.127,0.729) (0.169,0.735) (0.211,0.742) (0.254,0.748) (0.296,0.754) (0.338,0.761) (0.380,0.767) (0.423,0.773) (0.465,0.780) (0.507,0.786) (0.550,0.792) (0.592,0.799) (0.634,0.805) (0.676,0.811) (0.719,0.818) (0.761,0.824) (0.803,0.830) (0.845,0.837) (0.888,0.843) (0.930,0.849) (1.000,1.000)};
  \node[red!85!black] at (-0.36,0.22) {$\tau^2(w)$};
  \node[red!85!black] at (1.42,0.22) {$\tau^2(w^*)$};
  \node[ptn, label=below:{$n$}] at (0,0) {};
  \node[ptn, label=below:{$n^*$}] at (1,0) {};
  \node[ptp, label=right:{$p$}] at (0,1) {};
  \node[ptp, label=left:{$p^*$}] at (1,1) {};
\end{scope}
\end{tikzpicture}%
}
\caption{The accessory half twist $\tau$ about $\gamma$ exchanges $p$ and $p^*$ and carries the standard Whitney arcs $w,w^*$ to the arcs shown in the middle. The right shows the full twist induced by $\tau^2.$}
\label{fig:halftwist}
\end{figure}
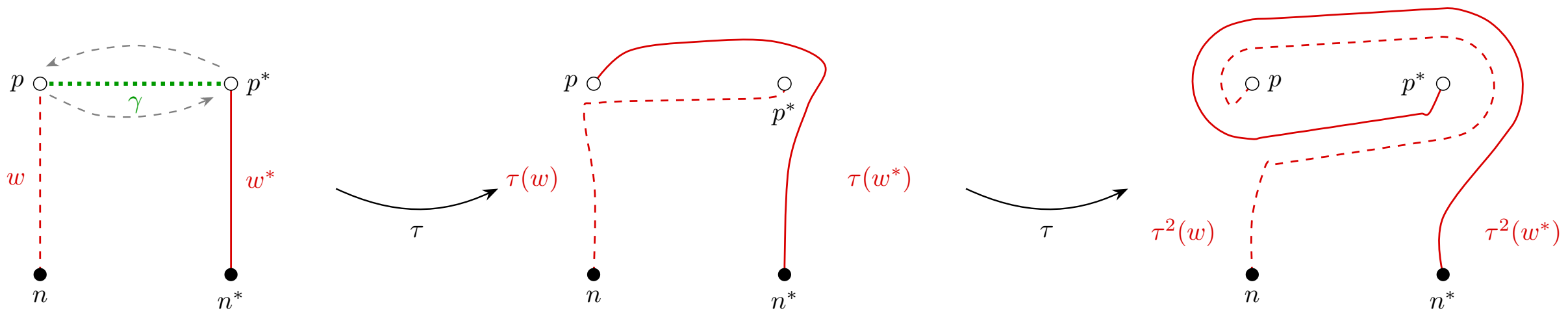

On the source sphere, choose an arc $\gamma$ from $p$ to $p^*$ shown in Figure~\ref{fig:halftwist}. Since $\Sigma$ is a standard immersion, the loop $f(\gamma)$ bounds a clean framed accessory disk in $S^4$ away from $\Sigma$. The accessory-disk rotation of \cite[Lemma 3.9]{ST22}, applied as in \cite[Theorem 1.2]{JKRS21}, gives an ambient motion inducing a half twist $\tau$ about $\gamma$. This motion exchanges $p$ and $p^*$ and fixes $n$ and $n^*$. Even powers introduce full twists.

After matching endpoints, the original argument asserts that $w$ and $v$ are now isotopic relative to points in $P$ if and only if the loop $w\cup v$ (with either orientation) is null homologous in the annulus $S^2-\{p^*,n^*\}$. After applying $\tau$ to match the endpoints even powers of $\tau$ can then be applied so that the loop $w\cup v$ satisfies the homological condition above. Figure 2 shows that the reverse implication of this condition may fail.

\begin{figure}[H]
\centering
\resizebox{.58\linewidth}{!}{%
\begin{tikzpicture}[scale=1.15,
  cdash/.style={gray, dashed, line width=0.7pt},
  wcurve/.style={red!80!black, line width=0.9pt, line join=round},
  vcurve/.style={orange!90!black, line width=0.9pt, line join=round}]
\colorlet{wcol}{red!80!black}
\colorlet{vcol}{orange!90!black}
\begin{scope}
  \draw[line width=0.8pt] (0,0) circle (2.4);
  \draw[line width=0.8pt] (0,0) circle (0.42);
  \draw[cdash] plot coordinates {(1.650,0.000) (1.650,0.033) (1.649,0.066) (1.647,0.099) (1.645,0.132) (1.642,0.165) (1.638,0.197) (1.634,0.230) (1.629,0.263) (1.623,0.295) (1.617,0.328) (1.610,0.360) (1.603,0.392) (1.595,0.424) (1.586,0.456) (1.576,0.487) (1.566,0.519) (1.556,0.550) (1.544,0.581) (1.532,0.612) (1.520,0.642) (1.507,0.672) (1.493,0.702) (1.479,0.732) (1.464,0.761) (1.448,0.791) (1.432,0.819) (1.416,0.848) (1.398,0.876) (1.381,0.904) (1.362,0.931) (1.343,0.958) (1.324,0.985) (1.304,1.011) (1.283,1.037) (1.262,1.062) (1.241,1.087) (1.219,1.112) (1.197,1.136) (1.174,1.160) (1.150,1.183) (1.126,1.206) (1.102,1.228) (1.077,1.250) (1.052,1.271) (1.026,1.292) (1.000,1.312) (0.974,1.332) (0.947,1.351) (0.920,1.370) (0.892,1.388) (0.864,1.405) (0.836,1.422) (0.808,1.439) (0.779,1.455) (0.749,1.470) (0.720,1.485) (0.690,1.499) (0.660,1.512) (0.630,1.525) (0.599,1.537) (0.568,1.549) (0.537,1.560) (0.506,1.571) (0.474,1.580) (0.443,1.589) (0.411,1.598) (0.379,1.606) (0.347,1.613) (0.314,1.620) (0.282,1.626) (0.249,1.631) (0.217,1.636) (0.184,1.640) (0.151,1.643) (0.118,1.646) (0.085,1.648) (0.052,1.649) (0.019,1.650) (-0.013,1.650) (-0.046,1.649) (-0.079,1.648) (-0.112,1.646) (-0.145,1.644) (-0.178,1.640) (-0.211,1.636) (-0.243,1.632) (-0.276,1.627) (-0.308,1.621) (-0.341,1.614) (-0.373,1.607) (-0.405,1.600) (-0.437,1.591) (-0.469,1.582) (-0.500,1.572) (-0.531,1.562) (-0.563,1.551) (-0.593,1.540) (-0.624,1.527) (-0.655,1.515) (-0.685,1.501) (-0.715,1.487) (-0.744,1.473) (-0.773,1.458) (-0.802,1.442) (-0.831,1.425) (-0.859,1.409) (-0.887,1.391) (-0.915,1.373) (-0.942,1.355) (-0.969,1.335) (-0.996,1.316) (-1.022,1.296) (-1.047,1.275) (-1.073,1.254) (-1.098,1.232) (-1.122,1.210) (-1.146,1.187) (-1.169,1.164) (-1.192,1.140) (-1.215,1.116) (-1.237,1.092) (-1.259,1.067) (-1.280,1.042) (-1.300,1.016) (-1.320,0.990) (-1.340,0.963) (-1.359,0.936) (-1.377,0.909) (-1.395,0.881) (-1.412,0.853) (-1.429,0.825) (-1.445,0.796) (-1.461,0.767) (-1.476,0.737) (-1.490,0.708) (-1.504,0.678) (-1.518,0.648) (-1.530,0.617) (-1.542,0.586) (-1.554,0.556) (-1.564,0.524) (-1.575,0.493) (-1.584,0.461) (-1.593,0.430) (-1.601,0.398) (-1.609,0.366) (-1.616,0.333) (-1.622,0.301) (-1.628,0.269) (-1.633,0.236) (-1.637,0.203) (-1.641,0.171) (-1.644,0.138) (-1.647,0.105) (-1.648,0.072) (-1.650,0.039) (-1.650,0.006) (-1.649,-0.021) (-1.647,-0.047) (-1.642,-0.073) (-1.636,-0.098) (-1.628,-0.123) (-1.618,-0.147) (-1.606,-0.170) (-1.593,-0.192) (-1.578,-0.213) (-1.561,-0.233) (-1.543,-0.252) (-1.524,-0.269) (-1.503,-0.285) (-1.481,-0.299) (-1.459,-0.312) (-1.435,-0.323) (-1.411,-0.332) (-1.386,-0.339) (-1.361,-0.345) (-1.335,-0.348) (-1.309,-0.350) (-1.283,-0.350) (-1.257,-0.347) (-1.231,-0.343) (-1.206,-0.337) (-1.181,-0.329) (-1.157,-0.320) (-1.134,-0.308) (-1.112,-0.295) (-1.090,-0.280) (-1.070,-0.264) (-1.051,-0.246) (-1.033,-0.227) (-1.017,-0.206) (-1.003,-0.185) (-0.990,-0.162) (-0.979,-0.139) (-0.969,-0.115) (-0.962,-0.090) (-0.956,-0.065) (-0.952,-0.039) (-0.950,-0.013) (-0.950,0.028) (-0.948,0.066) (-0.944,0.104) (-0.939,0.142) (-0.933,0.179) (-0.925,0.216) (-0.916,0.253) (-0.905,0.290) (-0.892,0.326) (-0.879,0.361) (-0.864,0.396) (-0.847,0.430) (-0.829,0.463) (-0.810,0.496) (-0.790,0.528) (-0.768,0.559) (-0.745,0.590) (-0.721,0.619) (-0.695,0.647) (-0.669,0.674) (-0.642,0.701) (-0.613,0.726) (-0.584,0.750) (-0.553,0.772) (-0.522,0.794) (-0.490,0.814) (-0.457,0.833) (-0.423,0.851) (-0.389,0.867) (-0.354,0.882) (-0.318,0.895) (-0.282,0.907) (-0.246,0.918) (-0.209,0.927) (-0.172,0.934) (-0.134,0.940) (-0.096,0.945) (-0.059,0.948) (-0.021,0.950) (0.017,0.950) (0.055,0.948) (0.093,0.945) (0.131,0.941) (0.168,0.935) (0.206,0.928) (0.242,0.919) (0.279,0.908) (0.315,0.896) (0.351,0.883) (0.386,0.868) (0.420,0.852) (0.454,0.835) (0.487,0.816) (0.519,0.796) (0.550,0.774) (0.581,0.752) (0.610,0.728) (0.639,0.703) (0.667,0.677) (0.693,0.650) (0.718,0.622) (0.743,0.592) (0.766,0.562) (0.788,0.531) (0.808,0.499) (0.828,0.467) (0.846,0.433) (0.862,0.399) (0.877,0.364) (0.891,0.329) (0.904,0.293) (0.915,0.257) (0.924,0.220) (0.932,0.183) (0.939,0.145) (0.944,0.108) (0.947,0.070) (0.949,0.032) (0.950,-0.008) (0.952,-0.034) (0.955,-0.060) (0.961,-0.085) (0.968,-0.110) (0.977,-0.135) (0.988,-0.158) (1.000,-0.181) (1.015,-0.203) (1.030,-0.223) (1.048,-0.243) (1.066,-0.261) (1.086,-0.277) (1.108,-0.292) (1.130,-0.306) (1.153,-0.318) (1.177,-0.328) (1.202,-0.336) (1.227,-0.342) (1.252,-0.347) (1.278,-0.349) (1.304,-0.350) (1.330,-0.349) (1.356,-0.346) (1.381,-0.340) (1.406,-0.333) (1.431,-0.325) (1.455,-0.314) (1.477,-0.302) (1.499,-0.288) (1.520,-0.272) (1.540,-0.255) (1.558,-0.237) (1.575,-0.217) (1.590,-0.196) (1.604,-0.174) (1.616,-0.151) (1.626,-0.127) (1.635,-0.102) (1.641,-0.077) (1.646,-0.052) (1.649,-0.026) (1.650,0.000) (1.650,0.000)} -- cycle;
  \draw[wcurve] plot coordinates {(-1.300,0.000) (-1.300,-0.025) (-1.300,-0.049) (-1.300,-0.074) (-1.300,-0.098) (-1.300,-0.123) (-1.300,-0.147) (-1.300,-0.172) (-1.300,-0.197) (-1.300,-0.221) (-1.300,-0.246) (-1.300,-0.270) (-1.300,-0.295) (-1.300,-0.320) (-1.300,-0.344) (-1.300,-0.369) (-1.300,-0.393) (-1.300,-0.418) (-1.300,-0.442) (-1.300,-0.467) (-1.300,-0.492) (-1.300,-0.516) (-1.300,-0.541) (-1.300,-0.565) (-1.300,-0.590) (-1.300,-0.615) (-1.300,-0.639) (-1.300,-0.664) (-1.300,-0.688) (-1.300,-0.713) (-1.300,-0.737) (-1.300,-0.762) (-1.300,-0.787) (-1.300,-0.811) (-1.300,-0.836) (-1.299,-0.872) (-1.295,-0.916) (-1.287,-0.959) (-1.274,-0.999) (-1.258,-1.039) (-1.237,-1.077) (-1.214,-1.113) (-1.186,-1.147) (-1.156,-1.181) (-1.122,-1.212) (-1.086,-1.242) (-1.066,-1.257) (-1.046,-1.271) (-1.025,-1.285) (-1.004,-1.298) (-0.982,-1.311) (-0.959,-1.324) (-0.936,-1.336) (-0.912,-1.348) (-0.888,-1.359) (-0.863,-1.370) (-0.837,-1.381) (-0.811,-1.391) (-0.785,-1.401) (-0.758,-1.411) (-0.730,-1.420) (-0.702,-1.428) (-0.674,-1.437) (-0.645,-1.445) (-0.616,-1.452) (-0.587,-1.460) (-0.557,-1.467) (-0.527,-1.473) (-0.496,-1.479) (-0.466,-1.485) (-0.435,-1.490) (-0.404,-1.495) (-0.372,-1.500) (-0.341,-1.504) (-0.309,-1.508) (-0.277,-1.511) (-0.244,-1.514) (-0.212,-1.517) (-0.180,-1.519) (-0.147,-1.521) (-0.115,-1.523) (-0.082,-1.524) (-0.049,-1.525) (-0.016,-1.525) (0.016,-1.525) (0.049,-1.525) (0.082,-1.524) (0.115,-1.523) (0.147,-1.521) (0.180,-1.519) (0.212,-1.517) (0.244,-1.514) (0.277,-1.511) (0.309,-1.508) (0.341,-1.504) (0.372,-1.500) (0.404,-1.495) (0.435,-1.490) (0.466,-1.485) (0.496,-1.479) (0.527,-1.473) (0.557,-1.467) (0.587,-1.460) (0.616,-1.452) (0.645,-1.445) (0.674,-1.437) (0.702,-1.428) (0.730,-1.420) (0.758,-1.411) (0.785,-1.401) (0.811,-1.391) (0.837,-1.381) (0.863,-1.370) (0.888,-1.359) (0.912,-1.348) (0.936,-1.336) (0.959,-1.324) (0.982,-1.311) (1.004,-1.298) (1.025,-1.285) (1.046,-1.271) (1.066,-1.257) (1.086,-1.242) (1.122,-1.212) (1.156,-1.181) (1.186,-1.147) (1.214,-1.113) (1.237,-1.077) (1.258,-1.039) (1.274,-0.999) (1.287,-0.959) (1.295,-0.916) (1.299,-0.872) (1.300,-0.848) (1.300,-0.824) (1.300,-0.799) (1.300,-0.774) (1.300,-0.750) (1.300,-0.725) (1.300,-0.701) (1.300,-0.676) (1.300,-0.651) (1.300,-0.627) (1.300,-0.602) (1.300,-0.578) (1.300,-0.553) (1.300,-0.529) (1.300,-0.504) (1.300,-0.479) (1.300,-0.455) (1.300,-0.430) (1.300,-0.406) (1.300,-0.381) (1.300,-0.356) (1.300,-0.332) (1.300,-0.307) (1.300,-0.283) (1.300,-0.258) (1.300,-0.234) (1.300,-0.209) (1.300,-0.184) (1.300,-0.160) (1.300,-0.135) (1.300,-0.111) (1.300,-0.086) (1.300,-0.061) (1.300,-0.037) (1.300,-0.012) (1.300,0.000)};
  \node[gray!80!black] at (0,1.87) {$d$};
  \node[wcol] at (0,-1.8) {$w$};
  \fill (-1.3,0) circle (1.6pt); \fill (1.3,0) circle (1.6pt);
\end{scope}
\draw[-{Stealth[length=6pt]}, line width=0.6pt] (2.75,0) -- (3.85,0) node[midway, above=2pt, align=center] {Dehn twist} node[midway, below=2pt] {about $d$};
\begin{scope}[shift={(6.6,0)}]
  \draw[line width=0.8pt] (0,0) circle (2.4);
  \draw[line width=0.8pt] (0,0) circle (0.42);
  \draw[cdash, gray!45] plot coordinates {(1.650,0.000) (1.650,0.033) (1.649,0.066) (1.647,0.099) (1.645,0.132) (1.642,0.165) (1.638,0.197) (1.634,0.230) (1.629,0.263) (1.623,0.295) (1.617,0.328) (1.610,0.360) (1.603,0.392) (1.595,0.424) (1.586,0.456) (1.576,0.487) (1.566,0.519) (1.556,0.550) (1.544,0.581) (1.532,0.612) (1.520,0.642) (1.507,0.672) (1.493,0.702) (1.479,0.732) (1.464,0.761) (1.448,0.791) (1.432,0.819) (1.416,0.848) (1.398,0.876) (1.381,0.904) (1.362,0.931) (1.343,0.958) (1.324,0.985) (1.304,1.011) (1.283,1.037) (1.262,1.062) (1.241,1.087) (1.219,1.112) (1.197,1.136) (1.174,1.160) (1.150,1.183) (1.126,1.206) (1.102,1.228) (1.077,1.250) (1.052,1.271) (1.026,1.292) (1.000,1.312) (0.974,1.332) (0.947,1.351) (0.920,1.370) (0.892,1.388) (0.864,1.405) (0.836,1.422) (0.808,1.439) (0.779,1.455) (0.749,1.470) (0.720,1.485) (0.690,1.499) (0.660,1.512) (0.630,1.525) (0.599,1.537) (0.568,1.549) (0.537,1.560) (0.506,1.571) (0.474,1.580) (0.443,1.589) (0.411,1.598) (0.379,1.606) (0.347,1.613) (0.314,1.620) (0.282,1.626) (0.249,1.631) (0.217,1.636) (0.184,1.640) (0.151,1.643) (0.118,1.646) (0.085,1.648) (0.052,1.649) (0.019,1.650) (-0.013,1.650) (-0.046,1.649) (-0.079,1.648) (-0.112,1.646) (-0.145,1.644) (-0.178,1.640) (-0.211,1.636) (-0.243,1.632) (-0.276,1.627) (-0.308,1.621) (-0.341,1.614) (-0.373,1.607) (-0.405,1.600) (-0.437,1.591) (-0.469,1.582) (-0.500,1.572) (-0.531,1.562) (-0.563,1.551) (-0.593,1.540) (-0.624,1.527) (-0.655,1.515) (-0.685,1.501) (-0.715,1.487) (-0.744,1.473) (-0.773,1.458) (-0.802,1.442) (-0.831,1.425) (-0.859,1.409) (-0.887,1.391) (-0.915,1.373) (-0.942,1.355) (-0.969,1.335) (-0.996,1.316) (-1.022,1.296) (-1.047,1.275) (-1.073,1.254) (-1.098,1.232) (-1.122,1.210) (-1.146,1.187) (-1.169,1.164) (-1.192,1.140) (-1.215,1.116) (-1.237,1.092) (-1.259,1.067) (-1.280,1.042) (-1.300,1.016) (-1.320,0.990) (-1.340,0.963) (-1.359,0.936) (-1.377,0.909) (-1.395,0.881) (-1.412,0.853) (-1.429,0.825) (-1.445,0.796) (-1.461,0.767) (-1.476,0.737) (-1.490,0.708) (-1.504,0.678) (-1.518,0.648) (-1.530,0.617) (-1.542,0.586) (-1.554,0.556) (-1.564,0.524) (-1.575,0.493) (-1.584,0.461) (-1.593,0.430) (-1.601,0.398) (-1.609,0.366) (-1.616,0.333) (-1.622,0.301) (-1.628,0.269) (-1.633,0.236) (-1.637,0.203) (-1.641,0.171) (-1.644,0.138) (-1.647,0.105) (-1.648,0.072) (-1.650,0.039) (-1.650,0.006) (-1.649,-0.021) (-1.647,-0.047) (-1.642,-0.073) (-1.636,-0.098) (-1.628,-0.123) (-1.618,-0.147) (-1.606,-0.170) (-1.593,-0.192) (-1.578,-0.213) (-1.561,-0.233) (-1.543,-0.252) (-1.524,-0.269) (-1.503,-0.285) (-1.481,-0.299) (-1.459,-0.312) (-1.435,-0.323) (-1.411,-0.332) (-1.386,-0.339) (-1.361,-0.345) (-1.335,-0.348) (-1.309,-0.350) (-1.283,-0.350) (-1.257,-0.347) (-1.231,-0.343) (-1.206,-0.337) (-1.181,-0.329) (-1.157,-0.320) (-1.134,-0.308) (-1.112,-0.295) (-1.090,-0.280) (-1.070,-0.264) (-1.051,-0.246) (-1.033,-0.227) (-1.017,-0.206) (-1.003,-0.185) (-0.990,-0.162) (-0.979,-0.139) (-0.969,-0.115) (-0.962,-0.090) (-0.956,-0.065) (-0.952,-0.039) (-0.950,-0.013) (-0.950,0.028) (-0.948,0.066) (-0.944,0.104) (-0.939,0.142) (-0.933,0.179) (-0.925,0.216) (-0.916,0.253) (-0.905,0.290) (-0.892,0.326) (-0.879,0.361) (-0.864,0.396) (-0.847,0.430) (-0.829,0.463) (-0.810,0.496) (-0.790,0.528) (-0.768,0.559) (-0.745,0.590) (-0.721,0.619) (-0.695,0.647) (-0.669,0.674) (-0.642,0.701) (-0.613,0.726) (-0.584,0.750) (-0.553,0.772) (-0.522,0.794) (-0.490,0.814) (-0.457,0.833) (-0.423,0.851) (-0.389,0.867) (-0.354,0.882) (-0.318,0.895) (-0.282,0.907) (-0.246,0.918) (-0.209,0.927) (-0.172,0.934) (-0.134,0.940) (-0.096,0.945) (-0.059,0.948) (-0.021,0.950) (0.017,0.950) (0.055,0.948) (0.093,0.945) (0.131,0.941) (0.168,0.935) (0.206,0.928) (0.242,0.919) (0.279,0.908) (0.315,0.896) (0.351,0.883) (0.386,0.868) (0.420,0.852) (0.454,0.835) (0.487,0.816) (0.519,0.796) (0.550,0.774) (0.581,0.752) (0.610,0.728) (0.639,0.703) (0.667,0.677) (0.693,0.650) (0.718,0.622) (0.743,0.592) (0.766,0.562) (0.788,0.531) (0.808,0.499) (0.828,0.467) (0.846,0.433) (0.862,0.399) (0.877,0.364) (0.891,0.329) (0.904,0.293) (0.915,0.257) (0.924,0.220) (0.932,0.183) (0.939,0.145) (0.944,0.108) (0.947,0.070) (0.949,0.032) (0.950,-0.008) (0.952,-0.034) (0.955,-0.060) (0.961,-0.085) (0.968,-0.110) (0.977,-0.135) (0.988,-0.158) (1.000,-0.181) (1.015,-0.203) (1.030,-0.223) (1.048,-0.243) (1.066,-0.261) (1.086,-0.277) (1.108,-0.292) (1.130,-0.306) (1.153,-0.318) (1.177,-0.328) (1.202,-0.336) (1.227,-0.342) (1.252,-0.347) (1.278,-0.349) (1.304,-0.350) (1.330,-0.349) (1.356,-0.346) (1.381,-0.340) (1.406,-0.333) (1.431,-0.325) (1.455,-0.314) (1.477,-0.302) (1.499,-0.288) (1.520,-0.272) (1.540,-0.255) (1.558,-0.237) (1.575,-0.217) (1.590,-0.196) (1.604,-0.174) (1.616,-0.151) (1.626,-0.127) (1.635,-0.102) (1.641,-0.077) (1.646,-0.052) (1.649,-0.026) (1.650,0.000) (1.650,0.000)} -- cycle;
  \draw[wcurve] plot coordinates {(-1.300,0.000) (-1.290,-0.031) (-1.280,-0.062) (-1.268,-0.092) (-1.256,-0.122) (-1.242,-0.150) (-1.228,-0.178) (-1.213,-0.206) (-1.196,-0.233) (-1.179,-0.259) (-1.161,-0.285) (-1.143,-0.310) (-1.123,-0.334) (-1.103,-0.358) (-1.082,-0.381) (-1.060,-0.403) (-1.038,-0.425) (-1.014,-0.446) (-0.990,-0.467) (-0.966,-0.487) (-0.941,-0.506) (-0.915,-0.525) (-0.888,-0.542) (-0.861,-0.560) (-0.834,-0.577) (-0.806,-0.593) (-0.777,-0.608) (-0.748,-0.623) (-0.719,-0.637) (-0.689,-0.651) (-0.658,-0.663) (-0.627,-0.676) (-0.596,-0.687) (-0.565,-0.698) (-0.533,-0.709) (-0.500,-0.718) (-0.468,-0.727) (-0.435,-0.736) (-0.402,-0.744) (-0.368,-0.751) (-0.335,-0.757) (-0.301,-0.763) (-0.267,-0.768) (-0.233,-0.773) (-0.199,-0.777) (-0.164,-0.780) (-0.130,-0.783) (-0.095,-0.785) (-0.061,-0.787) (-0.026,-0.787) (0.009,-0.787) (0.043,-0.787) (0.078,-0.786) (0.113,-0.784) (0.147,-0.782) (0.182,-0.779) (0.216,-0.775) (0.250,-0.771) (0.284,-0.766) (0.318,-0.760) (0.352,-0.754) (0.385,-0.747) (0.418,-0.740) (0.451,-0.732) (0.484,-0.723) (0.517,-0.714) (0.549,-0.703) (0.580,-0.693) (0.612,-0.682) (0.643,-0.670) (0.673,-0.657) (0.704,-0.644) (0.733,-0.630) (0.763,-0.616) (0.792,-0.600) (0.820,-0.585) (0.848,-0.568) (0.875,-0.551) (0.902,-0.534) (0.928,-0.515) (0.953,-0.496) (0.978,-0.477) (1.002,-0.457) (1.026,-0.436) (1.049,-0.414) (1.071,-0.392) (1.092,-0.369) (1.113,-0.346) (1.133,-0.322) (1.152,-0.297) (1.171,-0.272) (1.188,-0.246) (1.205,-0.220) (1.220,-0.192) (1.235,-0.164) (1.249,-0.136) (1.262,-0.107) (1.274,-0.077) (1.285,-0.047) (1.295,-0.016) (1.300,0.000)};
  \draw[vcurve] plot coordinates {(-1.300,0.000) (-1.299,-0.026) (-1.298,-0.051) (-1.297,-0.078) (-1.294,-0.103) (-1.281,-0.127) (-1.258,-0.135) (-1.233,-0.134) (-1.209,-0.127) (-1.187,-0.115) (-1.167,-0.099) (-1.150,-0.081) (-1.136,-0.059) (-1.125,-0.036) (-1.116,-0.011) (-1.109,0.015) (-1.103,0.041) (-1.097,0.068) (-1.091,0.095) (-1.085,0.122) (-1.079,0.149) (-1.072,0.176) (-1.065,0.203) (-1.057,0.230) (-1.049,0.257) (-1.041,0.283) (-1.031,0.309) (-1.021,0.335) (-1.011,0.361) (-1.000,0.387) (-0.988,0.412) (-0.975,0.437) (-0.962,0.461) (-0.948,0.486) (-0.934,0.510) (-0.919,0.533) (-0.904,0.556) (-0.888,0.579) (-0.871,0.601) (-0.854,0.623) (-0.836,0.645) (-0.817,0.666) (-0.799,0.686) (-0.779,0.706) (-0.759,0.725) (-0.739,0.744) (-0.718,0.763) (-0.696,0.781) (-0.675,0.798) (-0.652,0.815) (-0.630,0.831) (-0.606,0.846) (-0.583,0.861) (-0.559,0.875) (-0.535,0.889) (-0.510,0.902) (-0.485,0.914) (-0.460,0.926) (-0.434,0.937) (-0.408,0.947) (-0.382,0.957) (-0.356,0.966) (-0.329,0.974) (-0.302,0.981) (-0.275,0.988) (-0.248,0.994) (-0.221,0.999) (-0.193,1.004) (-0.166,1.008) (-0.138,1.011) (-0.110,1.013) (-0.082,1.014) (-0.054,1.015) (-0.027,1.015) (0.001,1.014) (0.029,1.013) (0.057,1.011) (0.085,1.008) (0.112,1.004) (0.140,0.999) (0.167,0.994) (0.194,0.988) (0.221,0.981) (0.248,0.974) (0.275,0.966) (0.301,0.957) (0.327,0.947) (0.353,0.936) (0.378,0.925) (0.404,0.913) (0.428,0.901) (0.453,0.888) (0.477,0.874) (0.501,0.859) (0.524,0.844) (0.547,0.828) (0.569,0.812) (0.591,0.795) (0.613,0.777) (0.634,0.758) (0.654,0.740) (0.674,0.720) (0.693,0.700) (0.712,0.680) (0.730,0.658) (0.748,0.637) (0.765,0.615) (0.781,0.592) (0.797,0.569) (0.812,0.546) (0.826,0.522) (0.840,0.498) (0.853,0.473) (0.865,0.448) (0.877,0.423) (0.888,0.397) (0.898,0.371) (0.907,0.345) (0.916,0.319) (0.923,0.292) (0.931,0.265) (0.937,0.238) (0.942,0.211) (0.947,0.183) (0.952,0.156) (0.955,0.128) (0.958,0.100) (0.962,0.073) (0.965,0.045) (0.968,0.017) (0.972,-0.010) (0.976,-0.037) (0.982,-0.064) (0.989,-0.090) (0.998,-0.115) (1.009,-0.140) (1.021,-0.164) (1.035,-0.187) (1.050,-0.208) (1.068,-0.229) (1.087,-0.247) (1.107,-0.265) (1.129,-0.280) (1.152,-0.294) (1.176,-0.305) (1.200,-0.315) (1.226,-0.323) (1.252,-0.329) (1.278,-0.332) (1.305,-0.333) (1.332,-0.333) (1.358,-0.330) (1.384,-0.325) (1.410,-0.318) (1.435,-0.309) (1.460,-0.298) (1.483,-0.285) (1.505,-0.270) (1.526,-0.254) (1.546,-0.236) (1.564,-0.216) (1.581,-0.196) (1.596,-0.173) (1.610,-0.150) (1.621,-0.126) (1.631,-0.101) (1.639,-0.075) (1.646,-0.049) (1.651,-0.022) (1.655,0.005) (1.657,0.033) (1.658,0.060) (1.659,0.088) (1.658,0.116) (1.657,0.144) (1.655,0.172) (1.653,0.199) (1.650,0.227) (1.646,0.255) (1.642,0.282) (1.638,0.310) (1.633,0.338) (1.628,0.365) (1.622,0.392) (1.616,0.420) (1.609,0.447) (1.602,0.474) (1.594,0.501) (1.586,0.527) (1.578,0.554) (1.569,0.581) (1.559,0.607) (1.549,0.633) (1.539,0.659) (1.529,0.685) (1.517,0.710) (1.506,0.736) (1.494,0.761) (1.482,0.786) (1.469,0.811) (1.456,0.836) (1.442,0.860) (1.428,0.884) (1.413,0.908) (1.399,0.932) (1.383,0.955) (1.368,0.979) (1.352,1.001) (1.336,1.024) (1.319,1.047) (1.302,1.069) (1.284,1.090) (1.266,1.112) (1.248,1.133) (1.230,1.154) (1.211,1.175) (1.192,1.195) (1.172,1.215) (1.152,1.235) (1.132,1.254) (1.112,1.273) (1.091,1.292) (1.070,1.310) (1.048,1.328) (1.026,1.346) (1.004,1.363) (0.982,1.380) (0.960,1.396) (0.937,1.412) (0.914,1.428) (0.890,1.443) (0.867,1.458) (0.843,1.473) (0.819,1.487) (0.795,1.501) (0.770,1.514) (0.745,1.527) (0.720,1.540) (0.695,1.552) (0.670,1.564) (0.644,1.575) (0.619,1.586) (0.593,1.597) (0.567,1.607) (0.540,1.616) (0.514,1.626) (0.488,1.635) (0.461,1.643) (0.434,1.651) (0.407,1.658) (0.380,1.665) (0.353,1.672) (0.326,1.678) (0.298,1.684) (0.271,1.689) (0.243,1.694) (0.216,1.698) (0.188,1.702) (0.160,1.706) (0.133,1.709) (0.105,1.711) (0.077,1.713) (0.049,1.715) (0.021,1.716) (-0.007,1.717) (-0.035,1.717) (-0.063,1.717) (-0.091,1.717) (-0.119,1.715) (-0.147,1.714) (-0.174,1.712) (-0.202,1.710) (-0.230,1.707) (-0.258,1.703) (-0.286,1.700) (-0.313,1.696) (-0.341,1.691) (-0.368,1.686) (-0.396,1.680) (-0.423,1.674) (-0.450,1.668) (-0.477,1.661) (-0.504,1.654) (-0.531,1.646) (-0.558,1.638) (-0.584,1.629) (-0.611,1.620) (-0.637,1.611) (-0.663,1.601) (-0.689,1.591) (-0.715,1.580) (-0.741,1.569) (-0.766,1.558) (-0.792,1.546) (-0.817,1.533) (-0.842,1.521) (-0.866,1.508) (-0.891,1.494) (-0.915,1.480) (-0.939,1.466) (-0.963,1.451) (-0.986,1.436) (-1.010,1.421) (-1.033,1.405) (-1.056,1.389) (-1.078,1.372) (-1.101,1.356) (-1.123,1.338) (-1.144,1.321) (-1.166,1.303) (-1.187,1.285) (-1.208,1.266) (-1.229,1.247) (-1.249,1.228) (-1.269,1.209) (-1.289,1.189) (-1.308,1.169) (-1.327,1.148) (-1.346,1.127) (-1.364,1.106) (-1.382,1.085) (-1.400,1.063) (-1.417,1.041) (-1.434,1.019) (-1.451,0.997) (-1.467,0.974) (-1.483,0.951) (-1.499,0.928) (-1.514,0.905) (-1.529,0.881) (-1.544,0.857) (-1.558,0.833) (-1.572,0.809) (-1.585,0.784) (-1.598,0.759) (-1.611,0.734) (-1.623,0.709) (-1.635,0.684) (-1.646,0.659) (-1.657,0.633) (-1.668,0.607) (-1.678,0.581) (-1.688,0.555) (-1.698,0.529) (-1.707,0.502) (-1.715,0.476) (-1.724,0.449) (-1.731,0.422) (-1.739,0.395) (-1.746,0.368) (-1.752,0.341) (-1.759,0.314) (-1.764,0.286) (-1.770,0.259) (-1.775,0.231) (-1.779,0.204) (-1.783,0.176) (-1.787,0.148) (-1.790,0.121) (-1.793,0.093) (-1.794,0.065) (-1.796,0.037) (-1.796,0.009) (-1.795,-0.018) (-1.794,-0.046) (-1.791,-0.073) (-1.787,-0.101) (-1.782,-0.128) (-1.776,-0.154) (-1.768,-0.181) (-1.759,-0.206) (-1.748,-0.232) (-1.736,-0.257) (-1.723,-0.281) (-1.709,-0.304) (-1.693,-0.327) (-1.677,-0.349) (-1.659,-0.369) (-1.640,-0.390) (-1.620,-0.409) (-1.600,-0.427) (-1.578,-0.444) (-1.556,-0.460) (-1.533,-0.476) (-1.510,-0.490) (-1.486,-0.504) (-1.462,-0.517) (-1.439,-0.531) (-1.417,-0.544) (-1.395,-0.559) (-1.376,-0.574) (-1.359,-0.590) (-1.342,-0.611) (-1.328,-0.635) (-1.318,-0.660) (-1.311,-0.684) (-1.307,-0.709) (-1.303,-0.735) (-1.301,-0.762) (-1.299,-0.789) (-1.296,-0.816) (-1.294,-0.844) (-1.291,-0.871) (-1.287,-0.899) (-1.282,-0.926) (-1.275,-0.952) (-1.268,-0.979) (-1.259,-1.004) (-1.248,-1.030) (-1.236,-1.054) (-1.223,-1.078) (-1.208,-1.101) (-1.192,-1.123) (-1.175,-1.145) (-1.157,-1.166) (-1.138,-1.186) (-1.118,-1.205) (-1.097,-1.223) (-1.076,-1.240) (-1.054,-1.257) (-1.031,-1.273) (-1.008,-1.288) (-0.984,-1.303) (-0.960,-1.317) (-0.935,-1.330) (-0.911,-1.343) (-0.885,-1.355) (-0.860,-1.366) (-0.834,-1.377) (-0.808,-1.388) (-0.782,-1.398) (-0.756,-1.407) (-0.730,-1.416) (-0.703,-1.425) (-0.676,-1.433) (-0.649,-1.440) (-0.622,-1.448) (-0.595,-1.455) (-0.568,-1.461) (-0.541,-1.467) (-0.513,-1.473) (-0.486,-1.479) (-0.458,-1.484) (-0.431,-1.488) (-0.403,-1.493) (-0.376,-1.497) (-0.348,-1.501) (-0.320,-1.504) (-0.292,-1.507) (-0.264,-1.510) (-0.237,-1.513) (-0.209,-1.515) (-0.181,-1.517) (-0.153,-1.519) (-0.125,-1.520) (-0.097,-1.521) (-0.069,-1.522) (-0.041,-1.523) (-0.013,-1.523) (0.015,-1.523) (0.043,-1.523) (0.071,-1.522) (0.099,-1.521) (0.127,-1.520) (0.155,-1.519) (0.183,-1.517) (0.211,-1.515) (0.239,-1.513) (0.266,-1.510) (0.294,-1.507) (0.322,-1.504) (0.350,-1.500) (0.378,-1.497) (0.405,-1.492) (0.433,-1.488) (0.460,-1.483) (0.488,-1.478) (0.515,-1.473) (0.543,-1.467) (0.570,-1.461) (0.597,-1.454) (0.624,-1.447) (0.651,-1.440) (0.678,-1.432) (0.705,-1.424) (0.731,-1.416) (0.758,-1.407) (0.784,-1.397) (0.810,-1.387) (0.836,-1.377) (0.862,-1.366) (0.887,-1.354) (0.912,-1.342) (0.937,-1.329) (0.962,-1.316) (0.986,-1.302) (1.009,-1.287) (1.033,-1.272) (1.055,-1.256) (1.077,-1.239) (1.099,-1.222) (1.119,-1.203) (1.139,-1.184) (1.158,-1.164) (1.176,-1.143) (1.193,-1.122) (1.209,-1.099) (1.224,-1.076) (1.237,-1.052) (1.249,-1.028) (1.259,-1.003) (1.268,-0.977) (1.276,-0.950) (1.282,-0.924) (1.287,-0.897) (1.291,-0.869) (1.294,-0.842) (1.295,-0.814) (1.296,-0.787) (1.296,-0.760) (1.295,-0.733) (1.292,-0.707) (1.287,-0.682) (1.281,-0.658) (1.271,-0.633) (1.257,-0.610) (1.240,-0.589) (1.223,-0.573) (1.203,-0.558) (1.182,-0.543) (1.159,-0.530) (1.136,-0.516) (1.112,-0.503) (1.089,-0.489) (1.065,-0.474) (1.043,-0.459) (1.020,-0.443) (0.999,-0.426) (0.978,-0.407) (0.959,-0.388) (0.940,-0.368) (0.922,-0.347) (0.906,-0.325) (0.890,-0.302) (0.876,-0.279) (0.863,-0.255) (0.851,-0.230) (0.841,-0.205) (0.832,-0.179) (0.824,-0.152) (0.817,-0.126) (0.812,-0.099) (0.808,-0.071) (0.805,-0.044) (0.802,-0.016) (0.800,0.012) (0.799,0.039) (0.797,0.067) (0.795,0.095) (0.793,0.123) (0.790,0.150) (0.786,0.178) (0.782,0.205) (0.776,0.232) (0.770,0.259) (0.763,0.286) (0.755,0.313) (0.746,0.339) (0.735,0.365) (0.724,0.390) (0.713,0.415) (0.700,0.440) (0.686,0.464) (0.672,0.488) (0.657,0.511) (0.641,0.534) (0.624,0.556) (0.606,0.577) (0.588,0.598) (0.569,0.619) (0.549,0.638) (0.529,0.657) (0.508,0.675) (0.487,0.693) (0.465,0.710) (0.442,0.726) (0.419,0.741) (0.395,0.756) (0.371,0.769) (0.346,0.782) (0.321,0.794) (0.296,0.806) (0.270,0.816) (0.244,0.826) (0.218,0.835) (0.191,0.842) (0.164,0.849) (0.137,0.856) (0.110,0.861) (0.083,0.865) (0.055,0.869) (0.027,0.871) (-0.000,0.873) (-0.028,0.874) (-0.056,0.874) (-0.084,0.873) (-0.112,0.871) (-0.139,0.868) (-0.167,0.864) (-0.194,0.860) (-0.221,0.855) (-0.249,0.848) (-0.275,0.841) (-0.302,0.833) (-0.328,0.825) (-0.354,0.815) (-0.380,0.805) (-0.406,0.793) (-0.431,0.781) (-0.455,0.768) (-0.480,0.755) (-0.504,0.741) (-0.527,0.726) (-0.550,0.710) (-0.572,0.693) (-0.594,0.676) (-0.615,0.658) (-0.636,0.640) (-0.656,0.621) (-0.676,0.601) (-0.695,0.581) (-0.713,0.560) (-0.731,0.538) (-0.748,0.516) (-0.764,0.494) (-0.780,0.471) (-0.795,0.447) (-0.809,0.423) (-0.822,0.399) (-0.835,0.374) (-0.847,0.349) (-0.858,0.324) (-0.869,0.298) (-0.878,0.272) (-0.887,0.245) (-0.895,0.219) (-0.902,0.192) (-0.909,0.165) (-0.915,0.138) (-0.920,0.110) (-0.925,0.083) (-0.930,0.055) (-0.935,0.028) (-0.940,0.001) (-0.946,-0.026) (-0.953,-0.053) (-0.960,-0.079) (-0.969,-0.105) (-0.980,-0.130) (-0.992,-0.154) (-1.006,-0.177) (-1.021,-0.199) (-1.038,-0.219) (-1.057,-0.239) (-1.077,-0.256) (-1.098,-0.273) (-1.120,-0.287) (-1.144,-0.300) (-1.168,-0.310) (-1.194,-0.319) (-1.219,-0.326) (-1.246,-0.330) (-1.272,-0.333) (-1.299,-0.333) (-1.326,-0.332) (-1.352,-0.328) (-1.378,-0.322) (-1.403,-0.314) (-1.428,-0.304) (-1.452,-0.292) (-1.475,-0.278) (-1.496,-0.262) (-1.516,-0.245) (-1.535,-0.226) (-1.552,-0.205) (-1.567,-0.184) (-1.581,-0.161) (-1.593,-0.137) (-1.603,-0.112) (-1.611,-0.086) (-1.617,-0.060) (-1.622,-0.033) (-1.625,-0.006) (-1.627,0.021) (-1.627,0.049) (-1.627,0.077) (-1.626,0.104) (-1.624,0.132) (-1.621,0.160) (-1.617,0.188) (-1.613,0.215) (-1.609,0.243) (-1.604,0.270) (-1.598,0.298) (-1.593,0.325) (-1.586,0.352) (-1.579,0.379) (-1.572,0.406) (-1.564,0.433) (-1.556,0.460) (-1.547,0.486) (-1.538,0.513) (-1.528,0.539) (-1.518,0.565) (-1.508,0.591) (-1.497,0.617) (-1.485,0.642) (-1.474,0.668) (-1.461,0.693) (-1.449,0.717) (-1.435,0.742) (-1.422,0.767) (-1.408,0.791) (-1.393,0.815) (-1.379,0.838) (-1.363,0.862) (-1.348,0.885) (-1.332,0.908) (-1.315,0.930) (-1.298,0.953) (-1.281,0.975) (-1.264,0.996) (-1.246,1.018) (-1.227,1.039) (-1.209,1.060) (-1.190,1.080) (-1.170,1.100) (-1.150,1.120) (-1.130,1.139) (-1.110,1.158) (-1.089,1.177) (-1.068,1.196) (-1.047,1.213) (-1.025,1.231) (-1.003,1.248) (-0.981,1.265) (-0.958,1.282) (-0.935,1.298) (-0.912,1.313) (-0.889,1.328) (-0.865,1.343) (-0.841,1.358) (-0.817,1.371) (-0.792,1.385) (-0.768,1.398) (-0.743,1.411) (-0.718,1.423) (-0.692,1.435) (-0.667,1.446) (-0.641,1.457) (-0.615,1.467) (-0.589,1.477) (-0.563,1.487) (-0.536,1.496) (-0.510,1.505) (-0.483,1.513) (-0.456,1.520) (-0.429,1.527) (-0.402,1.534) (-0.375,1.540) (-0.347,1.546) (-0.320,1.551) (-0.292,1.556) (-0.265,1.560) (-0.237,1.564) (-0.209,1.567) (-0.181,1.570) (-0.154,1.572) (-0.126,1.574) (-0.098,1.575) (-0.070,1.576) (-0.042,1.576) (-0.014,1.576) (0.014,1.576) (0.042,1.574) (0.070,1.573) (0.098,1.570) (0.125,1.568) (0.153,1.565) (0.181,1.561) (0.208,1.557) (0.236,1.552) (0.263,1.547) (0.291,1.541) (0.318,1.535) (0.345,1.528) (0.372,1.521) (0.399,1.514) (0.426,1.506) (0.452,1.497) (0.479,1.488) (0.505,1.479) (0.531,1.469) (0.557,1.458) (0.583,1.447) (0.608,1.436) (0.634,1.424) (0.659,1.412) (0.684,1.399) (0.708,1.386) (0.733,1.372) (0.757,1.358) (0.781,1.344) (0.804,1.329) (0.828,1.313) (0.851,1.297) (0.873,1.281) (0.896,1.265) (0.918,1.248) (0.940,1.230) (0.961,1.212) (0.982,1.194) (1.003,1.176) (1.024,1.157) (1.044,1.137) (1.064,1.117) (1.083,1.097) (1.102,1.077) (1.121,1.056) (1.139,1.035) (1.157,1.014) (1.175,0.992) (1.192,0.970) (1.208,0.947) (1.225,0.925) (1.241,0.902) (1.256,0.878) (1.271,0.855) (1.286,0.831) (1.300,0.807) (1.313,0.783) (1.326,0.758) (1.339,0.733) (1.351,0.708) (1.363,0.683) (1.375,0.657) (1.385,0.631) (1.396,0.605) (1.406,0.579) (1.415,0.553) (1.424,0.526) (1.432,0.500) (1.440,0.473) (1.447,0.446) (1.454,0.419) (1.461,0.392) (1.466,0.364) (1.472,0.337) (1.476,0.310) (1.481,0.282) (1.484,0.254) (1.487,0.227) (1.490,0.199) (1.492,0.171) (1.493,0.143) (1.494,0.116) (1.493,0.088) (1.492,0.061) (1.489,0.034) (1.485,0.008) (1.480,-0.018) (1.471,-0.043) (1.459,-0.066) (1.445,-0.086) (1.427,-0.104) (1.407,-0.119) (1.385,-0.129) (1.360,-0.135) (1.335,-0.134) (1.313,-0.122) (1.305,-0.096) (1.303,-0.070) (1.301,-0.043) (1.300,-0.018) (1.300,0.000)};
  \draw[wcol, line width=0.8pt, -{Stealth[length=5pt]}] (0.069,-0.787) -- (-0.051,-0.788);
  \draw[vcol, line width=0.8pt, -{Stealth[length=5pt]}] (-0.045,1.023) -- (0.075,1.016);
  \draw[vcol, line width=0.8pt, -{Stealth[length=5pt]}] (0.064,0.877) -- (-0.056,0.882);
  \draw[vcol, line width=0.8pt, -{Stealth[length=5pt]}] (-0.044,-1.525) -- (0.076,-1.525);
  \node[wcol] at (0,-0.6) {$w$};
  \node[vcol] at (0,-1.98) {$v\coloneqq T_d(w)$};
  \fill (-1.3,0) circle (1.6pt); \fill (1.3,0) circle (1.6pt);
\end{scope}
\end{tikzpicture}%
}
\caption{The annular counterexample in $X=S^2-\{p^*,n^*\}$. The curve $d$ bounds a disk in $X$ containing the endpoints of $w$. For $v=T_d(w)$, a winding-number calculation gives $[w\bar v]=0$ in $H_1(X;\integer)$, but $v$ is not isotopic to $w$ relative to $P$. In the covering-space conventions below, their lift classes are $[(8,5)]$ and $[(0,1)]$.}
\label{fig:annulus}
\end{figure}
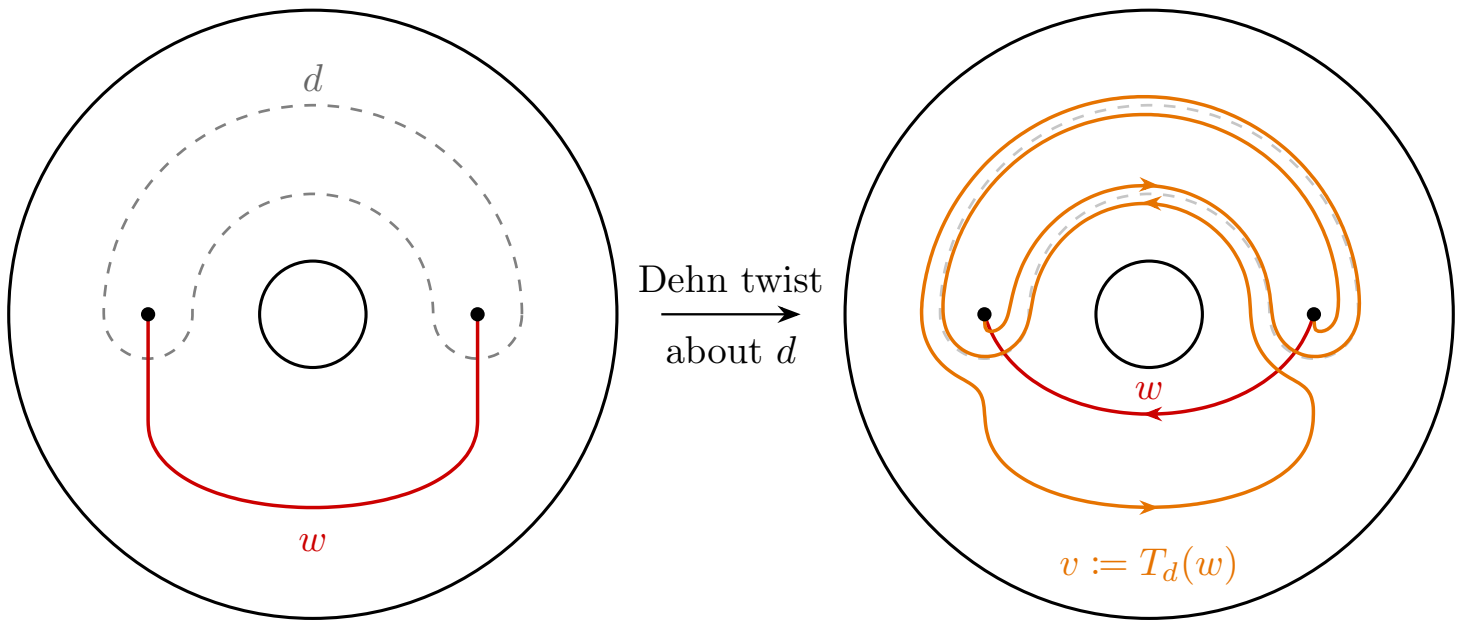

\subsection{Whitney arcs in the torus double cover}\label{subsec:cover}

Let $\pi\colon T^2\to S^2$ be the double cover branched over $P$. An embedded arc between distinct points of $P$, with interior disjoint from $P$, lifts to an essential simple closed curve on $T^2$. Its unoriented homology class is represented by a primitive vector. Together with the endpoint pair, this class determines the arc.

\begin{lemma}\label{lem:lift}
Suppose $a,b\subset S^2$ are embedded arcs with the same two distinct endpoints in $P$ and interiors disjoint from $P$. Then $a$ is isotopic to $b$ relative to $P$ if and only if
\[
[\pi^{-1}(a)]=\pm[\pi^{-1}(b)]\in H_1(T^2;\integer).
\]
\end{lemma}

\begin{proof}
An isotopy of $S^2$ fixing $P$ pointwise lifts to an isotopy of $T^2$, so isotopic arcs have lift classes agreeing up to sign.

Conversely, without loss of generality we may assume the common endpoints of $a$ and $b$ are $p$ and $n$. Choose a regular neighborhood $N$ of $a$ and set $s_a=\partial N$. Observe that $s_a$ is essential in $S^2- P$. The preimage $\pi^{-1}(N)$ is an annulus with core $\pi^{-1}(a)$, thus both components of $\pi^{-1}(s_a)$ are parallel to that core. Repeat the construction for $b$. If the lift classes of $a$ and $b$ agree up to sign, the lifts of $s_a$ and $s_b$ represent the same unoriented primitive vector. By \cite[Proposition 2.6]{FM12}, the curves $s_a$ and $s_b$ are homotopic in $S^2- P$, and hence isotopic \cite[Proposition 1.10]{FM12}.

By isotopy extension, we can arrange for $a$ and $b$ to lie in the twice-marked disk $D$ bounded by $s_b$. The pure mapping class group of $D$ acts transitively on isotopy classes of arcs joining $p$ to $n$. It is generated by a boundary-parallel Dehn twist, which can be supported away from $a$. Hence the orbit of $a$ consists of a single isotopy class, so $a$ and $b$ are isotopic. Extending this isotopy by the identity outside $D$ gives the required isotopy relative to $P$.
\end{proof}

\begin{figure}[H]
\centering
\resizebox{.25\linewidth}{!}{%
\begin{tikzpicture}[scale=1.1,
  edge/.style={line width=0.9pt},
  pt/.style={circle, fill=black, inner sep=1.6pt}]
\colorlet{wcol}{orange!90!black}
\colorlet{gcol}{green!60!black}
\draw[edge] (0,0) rectangle (4,4);
\draw[edge, -{Stealth[length=7pt]}] (1.9,0) -- (2.15,0);
\draw[edge, -{Stealth[length=7pt]}] (1.9,4) -- (2.15,4);
\draw[edge, -{Stealth[length=7pt] Stealth[length=7pt]}] (0,1.85) -- (0,2.2);
\draw[edge, -{Stealth[length=7pt] Stealth[length=7pt]}] (4,1.85) -- (4,2.2);
\draw[wcol, line width=1.4pt] (1,0) -- (1,4) node[above=2pt] {$\pi^{-1}(w)$};
\draw[gcol, line width=1.4pt] (0,3) -- (4,3) node[right=2pt] {$\pi^{-1}(\gamma)$};
\node[pt] at (1,3) {}; \node[above left=1pt] at (1,3) {$p$};
\node[pt] at (3,3) {}; \node[above=2pt] at (3,3) {$p^*$};
\node[pt] at (1,1) {}; \node[left=3pt] at (1,1) {$n$};
\node[pt] at (3,1) {}; \node[below=2pt] at (3,1) {$n^*$};
\end{tikzpicture}%
}
\caption{A fundamental square for the torus double cover. The quotient by the branched covering map is the four-marked sphere. The lift of $\gamma$ is horizontal and the lift of $w$ is vertical. These give the classes $[(1,0)]$ and $[(0,1)]$. The square is translated to place the branch points in its interior.}
\label{fig:square}
\end{figure}
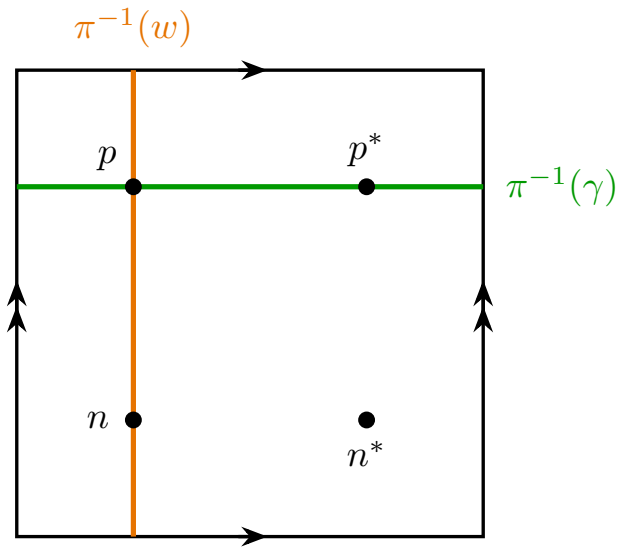

Choose the homology basis so that
\[
[\pi^{-1}(\gamma)]=[(1,0)],\qquad [\pi^{-1}(w)]=[(0,1)],
\]
with orientations chosen as needed. Figure~\ref{fig:square} shows these conventions. A half twist about $\gamma$ lifts to a Dehn twist about $\pi^{-1}(\gamma)$. For one handedness, its homological action in the torus double cover is
\[
A=\begin{pmatrix}1&1\\0&1\end{pmatrix},\qquad A^k(0,1)=(k,1).
\]
Thus the accessory half twist reaches only the classes $\pm[(k,1)]$. In particular, it cannot carry $w$ to an arc with lift class $\pm[(2,3)]$ or to the arc of class $[(8,5)]$ as in Figure~\ref{fig:annulus}. Corollary~\ref{cor:transitive} will show that these classes are realized by boundary arcs of ambient images of $W_0$, so this obstruction concerns actual Whitney arcs.

\section{A clean zero-framed spanning disk}\label{sec:disk}

\begin{definition}
Let $F\subset X^4$ be a compact oriented smoothly immersed surface, and let $c$ be a simple closed curve in its regular part. A \emph{clean spanning disk} for $c$ is an embedded disk $D\subset X^4$ satisfying
\[
\partial D=c,\qquad \operatorname{int}(D)\cap F=\emptyset,\qquad TD\cap TF=Tc\ \text{along } c.
\]
\end{definition}

The tangent-plane condition makes the normal line bundle $\nu_F c$ inject into $\nu D|_c$. We identify it with its image. The \emph{relative Euler number} $e(\nu D,\nu_F c)\in\integer$ is the winding number of a nowhere vanishing section of this line bundle in a trivialization of $\nu D$. The disk is \emph{zero-framed} if this number is zero, equivalently if the section extends to a nowhere vanishing section of $\nu D$.

Let $R\subset S^2$ be a disk neighborhood of $w$ containing $p,n$ in its interior and disjoint from $p^*,n^*$. Let $c_0=\partial R$ and $c=f(c_0)$. Since $f$ is injective near $c_0$, the curve $c$ lies in the regular part of $\Sigma$.

\begin{lemma}[Spanning disk lemma]\label{lem:disk}
The curve $c$ bounds a clean zero-framed spanning disk $D\subset S^4$.
\end{lemma}

\begin{proof}
The idea is to push the disk $f(R)\subset\Sigma$ off $\Sigma$, and then to remove the two points where the pushed off disk meets the other sheet by a Whitney move along a parallel copy of $W_0$.

\emph{Step 1:} In the standard local model for a finger move and its inverse Whitney disk, there are coordinates $(x,y,z,t)$ in which $\Sigma$ consists of the two sheets
\[
S_0=\{z=0,\ t=0\},\qquad S_1=\{y=0,\ z=x^2-1\},
\]
and
\[
W_0=\{(x,0,z,0): -1\le x\le 1,\ x^2-1\le z\le 0\}.
\]
The sheets meet in the two points $(\pm1,0,0,0)$, with opposite intersection sign. In these local coordinates $f(w)=W_0\cap S_0$. We take $R$ so that $f(R)$ is a disk in $S_0$ inside this chart.

\emph{Step 2:} Choose a smooth function $\varphi\colon f(R)\to[0,\delta]$ that vanishes on $c$ with strictly positive inward derivative, is positive in the interior, and is identically $\delta$ near $f(w)$. Let $D_0$ be its graph in the $t$-direction,
\[
D_0=\{(x,y,0,\varphi(x,y)):(x,y)\in f(R)\}.
\]
Then $D_0$ is an embedded disk with $\partial D_0=c$ whose interior misses $S_0$, and $TD_0\cap TS_0=Tc$ along $c$. Since $D_0\subset\{z=0\}$, it meets $S_1$ exactly in the two points $(\pm1,0,0,\delta)$, transversely and with opposite signs.

\emph{Step 3:} Let $W_\delta=W_0+\delta\,\partial_t$. Hence $W_\delta$ inherits from $W_0$ the structure of a framed Whitney disk, now pairing the two points of $D_0\cap S_1$. $W_\delta$ has boundary one arc on $D_0$ and one arc on $S_1$, its interior is disjoint from $D_0\cup\Sigma$, and the translate of the Whitney framing of $W_0$ is a Whitney framing of $W_\delta$. The Whitney move of $D_0$ along $W_\delta$ is supported near $W_\delta$, hence in $t>0$ and away from $c$. It removes the two points of $D_0\cap S_1$ and creates no new intersections, giving an embedded disk $D$ with $D\cap\Sigma=c$ that agrees with $D_0$ near $c$. In particular $TD\cap T\Sigma=Tc$ along $c$, so $D$ is a clean spanning disk.

\emph{Step 4:} Since $D_0$ and $S_0$ lie in the 3-space $\{z=0\}$, the vector field $\partial_z$ is a nowhere-vanishing section of $\nu D_0$ over all of $D_0$. Along $c$, the inward normal $n_{\mathrm{in}}$ to $c$ in $S_0$ spans $\nu_\Sigma c$ and is orthogonal to $\partial_z$. So its image in $\nu D_0$, which is nonzero because $D_0$ is not tangent to $S_0$ along $c$, lies in the line subbundle $\partial_z^{\perp}\subset\nu D_0$. That line bundle is trivial over the disk $D_0$. A nonvanishing section of a trivial line bundle over the circle $c$ extends over $D_0$, so $e(\nu D_0,\nu_\Sigma c)=0$. The Whitney move is an ambient isotopy fixed near $c$ carrying $D_0$ to $D$, and relative Euler numbers are invariant under such isotopies. Hence $e(\nu D,\nu_\Sigma c)=0$, and $D$ is zero-framed.
\end{proof}

\section{The tube trick}\label{sec:tube}

The four-dimensional tube trick\footnote{For other formulations of the tube trick, see \cite[Figure 18]{GGH25} and \cite[Figure 1]{Hir05}.} uses the null-homotopy of a $4\pi$ rotation in $\mathrm{SO}(3)$ to realize a squared Dehn twist. We give our construction of it here.

\begin{lemma}[Tube trick]\label{lem:tube}
Let $F\subset X^4$ be a compact oriented smoothly immersed surface, and let $c$ be a simple closed curve in its regular part. If $c$ bounds a clean zero-framed spanning disk $D$, there is an ambient isotopy $\Psi_u$ of $X^4$, supported in a neighborhood of $D$, such that $\Psi_0=\mathrm{id}$, $\Psi_1(F)=F$, and the induced mapping class on $F$ is $T_c^2$, supported in an annular neighborhood of $c$. The inverse mapping class $T_c^{-2}$ is also realized.
\end{lemma}

\begin{figure}[H]
\centering
\resizebox{.64\linewidth}{!}{%
\begin{tikzpicture}[line cap=round,line join=round,font=\footnotesize,
  >={Stealth[length=1.5mm]},
  declare function={
    clip01(\t) = min(max(\t,0),1);
    sm(\t)     = clip01(\t)^3*(10-15*clip01(\t)+6*clip01(\t)^2);
    lam(\r)    = sm((\r-0.66)/0.22);     
    tht(\s)    = sm((\s+1)/2);           
  }]
  \def\W{7.6}\def\H{4.9}
  \def\rz{0.55}            
  \def\ra{0.66}\def\rb{0.88}   
  \def\se{0.85}            

  \fill[warm!18]  (0,0) rectangle (\W,\H);
  \fill[acc!16]   (0,0) rectangle (\ra*\W,\H);
  \fill[black!14] (\rb*\W,0) rectangle (\W,\H);
  \fill[black!14] (0,0) rectangle (\W,{\H*(1-\se)/2});
  \fill[black!14] (0,{\H*(1+\se)/2}) rectangle (\W,\H);
  \draw[black!70] (0,0) rectangle (\W,\H);
  \draw[black!40,densely dashed] (\ra*\W,0) -- (\ra*\W,\H);
  \draw[black!40,densely dashed] (\rb*\W,0) -- (\rb*\W,\H);
  \draw[black!40,densely dashed] (0,{\H*(1-\se)/2}) -- (\W,{\H*(1-\se)/2});
  \draw[black!40,densely dashed] (0,{\H*(1+\se)/2}) -- (\W,{\H*(1+\se)/2});

  \draw[acc!80!black,very thick] (\rz*\W,0) -- (\rz*\W,\H);
  \draw[black,very thick] (0,\H/2) -- (\rz*\W,\H/2);
  \fill (\rz*\W,\H/2) circle (0.07);
  \node[acc!80!black,anchor=south,rotate=90] at (\rz*\W-0.08,0.28*\H) {$F=C\times I$};
  \node[anchor=north] at (\rz*\W/2,\H/2-0.05) {$D$};
  \node[anchor=north west] at (\rz*\W+0.05,\H/2-0.05) {$c$};

  \node[acc!80!black,align=center] at (0.27*\W,0.75*\H) {$\lambda=0$:\\ $\rho(\theta(s))$};
  \node[warm!60!black,align=center] at (0.77*\W,0.68*\H) {$H_{\lambda(|b|)}$\\ $(\theta(s))$};
  \node[black!70,rotate=90] at (0.94*\W,\H/2) {$\lambda=1$: $H_1=\mathrm{id}$};
  \node[black!70] at (0.27*\W,{\H*(1-\se)/4}) {$\theta=0$: $H_v(0)=\mathrm{id}$};
  \node[black!70] at (0.27*\W,{\H*(3+\se)/4}) {$\theta=4\pi$: $H_v(4\pi)=\mathrm{id}$};

  \node[anchor=north] at (0,-0.05) {$0$};
  \node[anchor=north] at (\rz*\W,-0.05) {$r_0$};
  \node[anchor=north] at (\W,-0.05) {$1$};
  \node[anchor=north] at (\W/2,-0.45) {$|b|$};
  \node[anchor=east] at (-0.08,0) {$s=-1$};
  \node[anchor=east] at (-0.08,\H/2) {$s=0$};
  \node[anchor=east] at (-0.08,\H) {$s=1$};

  \begin{scope}[shift={(0,\H+0.5)}]
    \draw[->] (0,0) -- (\W+0.35,0) node[right] {$|b|$};
    \draw[->] (0,0) -- (0,1.55) node[above] {$\lambda$};
    \draw[black!50,densely dashed] (0,1.2) -- (\W,1.2);
    \draw[black!50,densely dashed] (\rz*\W,0) -- (\rz*\W,0.42);
    \draw[acc!80!black,thick,domain=0:1,samples=120,smooth]
      plot ({\W*\x},{1.2*lam(\x)});
    \node[left] at (0,1.2) {$1$};
  \end{scope}

  \begin{scope}[shift={(\W+1.4,0)}]
    \draw[->] (0,0) -- (2.9,0) node[right] {$\theta$};
    \draw[->] (0,0) -- (0,\H+0.3) node[above] {$s$};
    \draw[black!50,densely dashed] (2.4,0) -- (2.4,\H);
    \draw[black!50,densely dashed] (1.2,0) -- (1.2,\H/2);
    \draw[acc!80!black,thick,domain=-1:1,samples=120,smooth]
      plot ({2.4*tht(\x)},{\H*(\x+1)/2});
    \node[below] at (1.2,0) {$2\pi$};
    \node[below] at (2.4,0) {$4\pi$};
  \end{scope}
\end{tikzpicture}%
}
\caption{The final map $\Psi_1$, indexed by radius $|b|$ and height $s$. Each point represents a spherical shell in $B^3\times[-1,1]$. In the blue region, $\Psi_1=\rho(\theta(s))$ and this region contains the annulus $C\times[-1,1]$. The orange region uses $H$ to interpolate to the identity, and the gray region is fixed. The matching graphs show the cutoff functions.}
\label{fig:tube}
\end{figure}
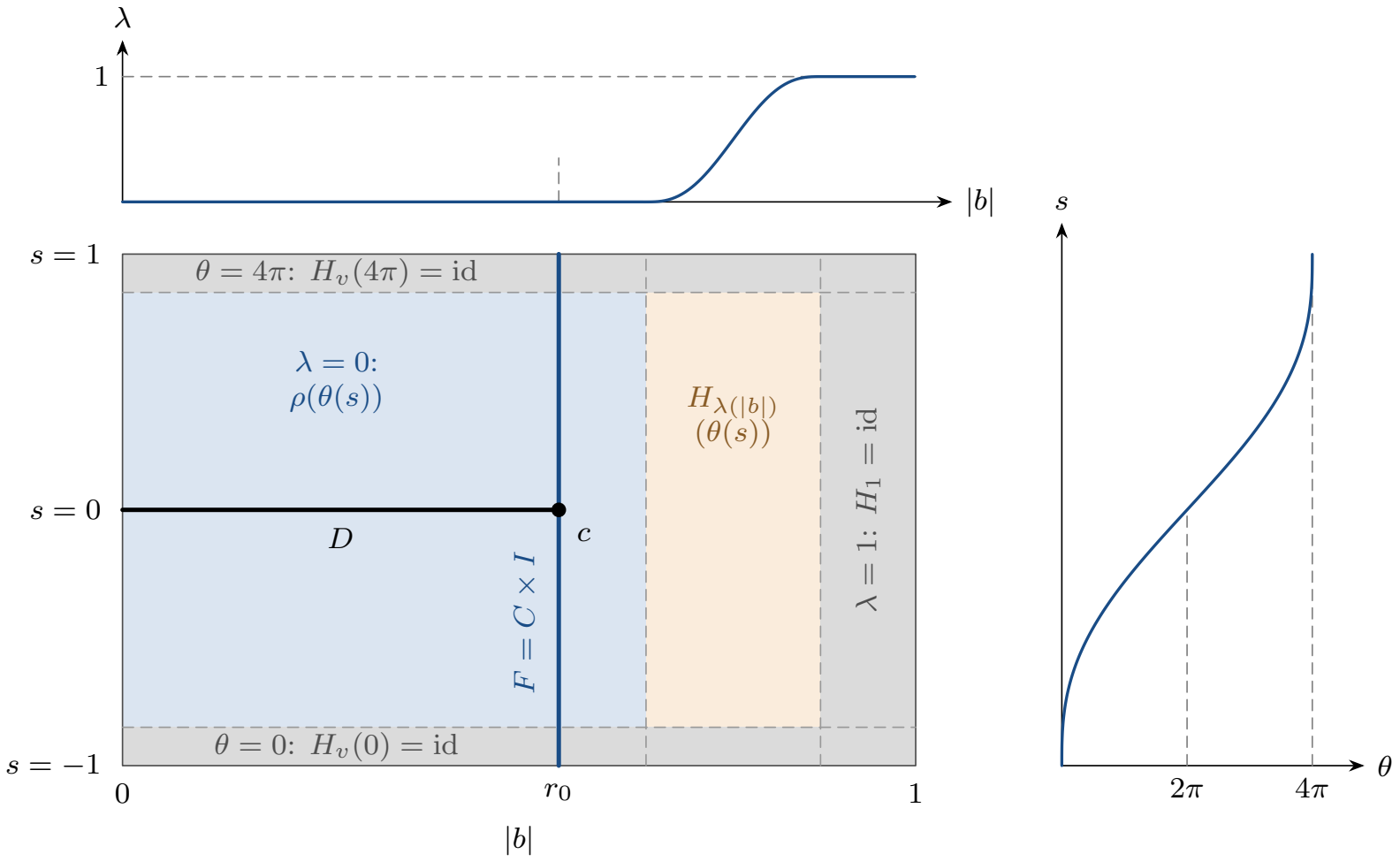

\begin{proof}
Let $\zeta$ be a nowhere vanishing section of $\nu D$ whose restriction to $c$ is a section of $\nu_F c\subset \nu D|_c$ (such a section exists because $D$ has zero framing). Let $\eta$ be a complementary normal section. Enlarge $D$ slightly across its boundary and extend $\zeta$ and $\eta$ over the added collar.

Next, thicken the enlarged disk in the $\eta$ direction and smooth corners to obtain a $B^3$. The $\zeta$ direction provides an interval $[-1,1]$. Since $\operatorname{int}(D)\cap F=\emptyset$, the added collar meets $F$ only along $c$. Since $F$ is compact and $TD\cap TF=Tc$, coordinates can be chosen so that $F\cap(B^3\times[-1,1])=C\times[-1,1]$, where $C$ is the equator of an interior concentric sphere of $B^3$ and $c=C\times\{0\}$. Identify $B^3$ with the unit ball in $\real^3$, and let $r_0<1$ denote the radius of $C$. Let $\rho(\phi)\in\mathrm{SO}(3)$ be the rotation by $\phi$ about the axis perpendicular to the equatorial disk. Choose a smooth $\theta\colon[-1,1]\to[0,4\pi]$ that is $0$ near $-1$ and $4\pi$ near $1$, and a smooth based null-homotopy $H\colon[0,1]\times[0,4\pi]\to\mathrm{SO}(3)$ of the $4\pi$ loop with $H_0(\phi)=\rho(\phi)$, $H_1(\phi)=\mathrm{id}$, and $H_v(0)=H_v(4\pi)=\mathrm{id}$ (such a homotopy exists since the loop is null-homotopic in $\mathrm{SO}(3)$). Next, choose a smooth cutoff $\lambda\colon[0,1]\to[0,1]$ that is $0$ near $[0,r_0]$ and $1$ near $1$. For $0\le u\le 1$ define $\Psi\colon(B^3\times[-1,1])\times[0,1]\to B^3\times[-1,1]$ by
\[
\Psi_u(b,s)=\bigl(H_{1-u+u\lambda(|b|)}(\theta(s))\,b,\ s\bigr).
\]
Each $\Psi_u$ preserves $|b|$ and $s$ and acts on each spherical shell by a rotation. Its inverse is obtained by applying the inverse rotation on the same shell, so $\Psi_u$ is a diffeomorphism. It is smooth at $b=0$ (since $\lambda$ is constant near $0$) and is the identity near $\partial(B^3\times[-1,1])$ (because of the boundary conditions on $H$, $\theta$, $\lambda$). Hence $\Psi$ extends by the identity to $X^4$, and $\Psi_0=\mathrm{id}$. Observe that on $C\times[-1,1]$ we have $\lambda=0$, so $\Psi_1(b,s)=(\rho(\theta(s))\,b,s)$ preserves the annulus and makes two full turns across it, inducing $T_c^2$ for one handedness (reversing the rotations gives $T_c^{-2}$).
\end{proof}

\section{The action on Whitney arcs}\label{sec:action}

We now show that the accessory half twist and the squared twist reach every arc needed for the stabilization argument. The endpoint condition determines which primitive classes must be reached and the two motions then give a reduction algorithm on those classes.

\subsection{The endpoint condition}

Choose coordinates on the torus so that the branch points lift to
\[
n=(0,0),\qquad p=\bigl(0,\tfrac12\bigr),\qquad n^*=\bigl(\tfrac12,0\bigr),\qquad p^*=\bigl(\tfrac12,\tfrac12\bigr),
\]
consistent with the homology basis fixed in Section~\ref{sec:gap}.

Let $\alpha$ be an arc in $S^2$ from $n$ to another branch point $q$, with interior disjoint from $P$. Its preimage in $T^2$ is an essential simple closed curve $\delta$ and meets the branch set exactly in $n$ and $q$. Up to sign, $\delta$ represents a primitive homology class $[(r,s)]$.

Lift $\delta$ to the universal cover starting at $(0,0)$, so that it ends at the coordinate $(r,s)$. $\tilde{q}$ is exactly half way along this lift which gives $\tilde q=\bigl(\tfrac r2,\tfrac s2\bigr)$.

The endpoint therefore depends only on the parity of $r$ and $s$. Indeed, an even coordinate becomes $0$ after halving and reducing modulo $1$, whereas an odd coordinate becomes $\tfrac12$. Hence
\begin{center}
\renewcommand{\arraystretch}{1.3}
\begin{tabular}{ccc}
parity of $(r,s)$ & $\bigl(\tfrac r2,\tfrac s2\bigr) \pmod{\integer^2}$ & other endpoint\\
\hline
$r$ even, $s$ odd & $\bigl(0,\tfrac12\bigr)$ & $p$\\
$r$ odd, $s$ odd & $\bigl(\tfrac12,\tfrac12\bigr)$ & $p^*$\\
$r$ odd, $s$ even & $\bigl(\tfrac12,0\bigr)$ & $n^*$
\end{tabular}
\end{center}
The case in which both coordinates are even is excluded because $(r,s)$ is primitive.

A Whitney arc starting at $n$ must end at $p$ or $p^*$, since its endpoints correspond to double points of opposite sign. These are exactly the two branch points with vertical coordinate $\tfrac12$, so the endpoint condition is precisely that $s$ be odd. The parity of $r$ determines which of $p$ and $p^*$ is the endpoint. Thus the relevant unoriented classes are
\[
\mathcal S=\{\pm[(r,s)]:\gcd(r,s)=1,\ s\ \text{odd}\}.
\]

\subsection{The two ambient motions}

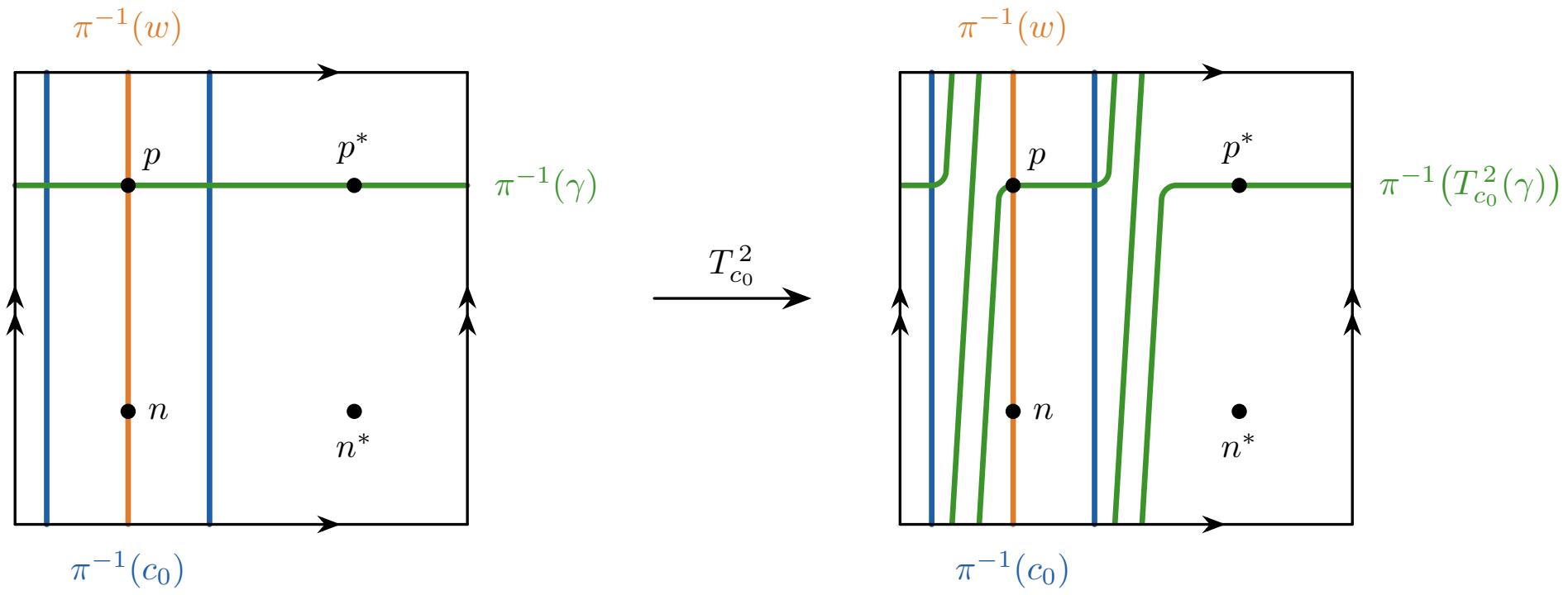
\begin{figure}[H]
\centering
\resizebox{.76\linewidth}{!}{%
\begin{tikzpicture}[line cap=round,line join=round,
  wcol/.style={color={rgb,255:red,222;green,125;blue,44}},
  gcol/.style={color={rgb,255:red,58;green,148;blue,42}},
  ccol/.style={color={rgb,255:red,31;green,95;blue,168}},
  one/.style={decoration={markings,mark=at position 0.72 with {\arrow{Stealth[length=2.4mm]}}},
              postaction={decorate}},
  two/.style={decoration={markings,
              mark=at position 0.47 with {\arrow{Stealth[length=2.4mm]}},
              mark=at position 0.53 with {\arrow{Stealth[length=2.4mm]}}},
              postaction={decorate}}]
  \def\S{4.6}         
  \def\cl{0.07}      
  \def\cr{0.43}

  \newcommand{\torusbase}{%
    \draw[ccol,line width=1.6pt] (\cl*\S,0) -- (\cl*\S,\S);
    \draw[ccol,line width=1.6pt] (\cr*\S,0) -- (\cr*\S,\S);
    \draw[wcol,line width=1.6pt] (0.25*\S,0) -- (0.25*\S,\S);
  }
  \newcommand{\torusframe}{%
    \draw[thick,one] (0,\S) -- (\S,\S);
    \draw[thick,one] (0,0) -- (\S,0);
    \draw[thick,two] (0,0) -- (0,\S);
    \draw[thick,two] (\S,0) -- (\S,\S);
    \fill (0.25*\S,0.75*\S) circle (2.2pt);
    \fill (0.75*\S,0.75*\S) circle (2.2pt);
    \fill (0.25*\S,0.25*\S) circle (2.2pt);
    \fill (0.75*\S,0.25*\S) circle (2.2pt);
    \node[anchor=south west] at (0.25*\S+0.03,0.75*\S+0.03) {$p$};
    \node[anchor=south] at (0.75*\S,0.75*\S+0.1) {$p^*$};
    \node[anchor=west] at (0.25*\S+0.08,0.25*\S) {$n$};
    \node[anchor=north] at (0.75*\S,0.25*\S-0.1) {$n^*$};
    \node[wcol,anchor=south] at (0.25*\S,\S+0.15) {$\pi^{-1}(w)$};
    \node[ccol,anchor=north] at (0.25*\S,-0.15) {$\pi^{-1}(c_0)$};
  }

  \begin{scope}
    \torusbase
    \draw[gcol,line width=1.6pt] (0,0.75*\S) -- (\S,0.75*\S);
    \torusframe
    \node[gcol,anchor=west] at (\S+0.15,0.75*\S) {$\pi^{-1}(\gamma)$};
  \end{scope}

  \draw[-{Stealth[length=3mm]},thick] (\S+1.9,0.5*\S) -- (\S+3.5,0.5*\S)
    node[midway,above] {$T_{c_0}^{\,2}$};

  \begin{scope}[shift={(\S+4.4,0)}]
    \torusbase
    \begin{scope}
      \clip (0,0) rectangle (\S,\S);
      \def\ta{0.10}\def\tb{0.22}\def\tc{0.46}\def\td{0.58}
      \foreach \k in {0,1,2,3,4}{
        \draw[gcol,line width=1.6pt,rounded corners=4pt]
          (0,{(0.75-\k)*\S}) -- (\ta*\S,{(0.75-\k)*\S}) -- (\tb*\S,{(2.75-\k)*\S})
          -- (\tc*\S,{(2.75-\k)*\S}) -- (\td*\S,{(4.75-\k)*\S}) -- (\S,{(4.75-\k)*\S});
      }
    \end{scope}
    \torusframe
    \node[gcol,anchor=west] at (\S+0.15,0.75*\S) {$\pi^{-1}\big(T_{c_0}^{\,2}(\gamma)\big)$};
  \end{scope}
\end{tikzpicture}%
}
\caption{The lift of the squared twist about $c_0=\partial R$. The two blue curves are the components of $\pi^{-1}(c_0)$, parallel to $\pi^{-1}(w)$. The map $T_{c_0}^2$ lifts to two twists about each component, fixing $\pi^{-1}(w)$ and changing the horizontal class by four vertical turns in total.}
\label{fig:lift}
\end{figure}

The accessory half twist induces a map on the torus double cover that acts on homology by
\[
A(r,s)=(r+s,s).
\]
For the second motion, apply Lemmas~\ref{lem:disk} and~\ref{lem:tube} to $c=f(c_0)$. The resulting ambient isotopy induces $T_{c_0}^2$ on the source sphere. Since $c_0$ surrounds $w$, its preimage consists of two parallel curves in the class $\pm[(0,1)]$. A Dehn twist about $c_0$ lifts to one twist about each curve, so its square lifts to four twists in total. For a suitable handedness, the action is
\[
B(r,s)=(r,s+4r).
\]
Figure~\ref{fig:lift} shows this lift. Both motions admit inverses, and their compositions are again ambient motions. Consequently every word in $A^{\pm1}$ and $B^{\pm1}$ is realized.

\begin{lemma}\label{lem:orbit}
The orbit of $\pm[(0,1)]$ under the group $G=\langle A,B\rangle$ is exactly $\mathcal S$.
\end{lemma}

\begin{proof}
The matrices
\[
A=\begin{pmatrix}1&1\\0&1\end{pmatrix},\qquad B=\begin{pmatrix}1&0\\4&1\end{pmatrix}
\]
have determinant one and preserve the parity of $s$, so the orbit lies in $\mathcal S$.

Conversely, let $[(r,s)]$ be primitive with $s$ odd. We reduce it to $\pm[(0,1)]$ in rounds. Each round has two steps, and in each step we slide one coordinate into a prescribed interval.

\emph{Step 1.} Applying $A^k$ replaces $r$ by $r+ks$ and leaves $s$ unchanged, so $r$ can be moved by integer multiples of $s$. Since $s$ is odd, the interval
\[
I_s=\Bigl[-\tfrac{|s|-1}{2},\ \tfrac{|s|-1}{2}\Bigr]
\]
contains exactly $|s|$ consecutive integers. It therefore contains exactly one term of this progression. Let $r'$ be that term where $r'=r+ks$, and record the power $A^k$. If $r'=0$, primitivity forces $s=\pm1$, and the reduction ends at $\pm[(0,1)]$.

\emph{Step 2.} Applying $B^\ell$ replaces $s$ by $s+4\ell r'$ and leaves $r'$ unchanged, so the available values of $s$ form a progression with step $4|r'|$. The interval
\[
J_{r'}=\bigl[-2|r'|,\ 2|r'|\bigr]
\]
has length $4|r'|$, so it contains one term of this progression. Let $s'$ be such a term where $s'=s+4\ell r'$, and record the power $B^\ell$. Because $s'$ is odd, it is not an endpoint of $J_{r'}$, so
\[
|s'|<2|r'|\le|s|-1<|s|.
\]

Each round that does not terminate strictly decreases the positive odd integer $|s|$, so the process stops at $\pm[(0,1)]$. Reversing the moves proves the claim.
\end{proof}

For example, the previously inaccessible class $\pm[(2,3)]$ reduces as follows:
\[
[(2,3)]\xrightarrow{\ A^{-1}\ }[(-1,3)]\xrightarrow{\ B\ }[(-1,-1)]\xrightarrow{\ A^{-1}\ }[(0,-1)].
\]
Thus $AB^{-1}A$ carries $\pm[(0,1)]$ to $\pm[(2,3)]$. The same reduction applies to the annular counterexample of class $[(8,5)]$.

Combining Lemmas~\ref{lem:orbit} and~\ref{lem:lift} with the endpoint calculation gives the following corollary.

\begin{corollary}\label{cor:transitive}
Let $v\subset S^2$ be an embedded arc from $n$ to $p$ or $p^*$, with interior disjoint from $P$. A composition of the accessory half twist, the tube trick, and their inverses induces a map on the source sphere carrying $w$ to an arc isotopic to $v$ relative to $P$.
\end{corollary}

\section{Proof of Theorem 1}\label{sec:proof}

Corollary~\ref{cor:transitive} aligns the boundary arcs up to isotopy on the source sphere. The following extension lemma turns that agreement into equality by an ambient isotopy.

\begin{lemma}\label{lem:extension}
Let $h_t$, $0\le t\le 1$, be an isotopy of $S^2$ with $h_0=\mathrm{id}$ fixing $P$ pointwise. There is an ambient isotopy $E_t$ of $S^4$ with $E_0=\mathrm{id}$ and
\[
E_t\circ f=f\circ h_t.
\]
In particular, $E_t(\Sigma)=\Sigma$ for all $t$.
\end{lemma}

\begin{proof}
Let $Y_t$ be the time-dependent vector field on $S^2$ generating $h_t$ and note that it vanishes at the four marked points. Away from the double points, $f$ is an embedding and $f_*Y_t$ extends to a tubular neighborhood of the sheet. Near a double point, in coordinates in which the two sheets are $\real^2\times\{0\}$ and $\{0\}\times\real^2$, the two pushed-forward fields have the form $Y_1(x)$ and $Y_2(y)$ with $Y_1(0)=Y_2(0)=0$, and the field $(Y_1(x),Y_2(y))$ on $\real^4$ restricts to the correct field on each sheet. A partition of unity gives a time-dependent vector field on $S^4$ extending $f_*Y_t$, and integrating it gives $E_t$.
\end{proof}

\begin{proof}[Proof of Theorem~\ref{thm:main}]
Let $v$ be the boundary arc of $V$ incident to $n$. By Corollary~\ref{cor:transitive}, there is an ambient isotopy of $S^4$ whose final map preserves $\Sigma$ setwise and carries $w$ on the source sphere to an arc $w'$ that is isotopic to $v$ relative to $P$. Extend this isotopy of arcs to an isotopy $h_t$ of $S^2$ fixing $P$, with $h_1(w')=v$. Lemma~\ref{lem:extension} realizes $h_t$ by an ambient isotopy of $S^4$. Concatenating the two motions gives an ambient isotopy $\Gamma_t$ whose final map $\Gamma$ preserves $\Sigma$ and carries $w$ onto $v$ on the source sphere.

Set $W=\Gamma(W_0)$. This is a clean framed Whitney disk with boundary arc $f(v)$. Its Whitney move is the image under $\Gamma$ of the move along $W_0$, so it produces the unknotted sphere $\Gamma(U)$.

The disks $V$ and $W$ therefore share a boundary arc, and their Whitney moves produce $K$ and an unknotted sphere. Reversing the move along $V$ and then performing the move along $W$ gives a length one arc-standard regular homotopy. By \cite[Proposition 3.4]{JKRS21}, one stabilization unknots $K$, and hence $u_{\mathrm{st}}(K)=1$.
\end{proof}

\section{Boundary agreement}\label{sec:boundary}
Consider a regular homotopy of length $r$ from $K$ to the unknot $U$, decomposed as in \cite[Section 2.2]{JKRS21} into $r$ finger moves from $K$ to the standard immersed sphere $\Sigma$ followed by $r$ Whitney moves from $\Sigma$ to $U$, with knotted Whitney disks $V_1,\dots,V_r$ and standard Whitney disks $W_1,\dots,W_r$.

\begin{definition}
The regular homotopy is \emph{doubly arc-standard} if its Whitney disks can be indexed so that
\[
\partial V_i=\partial W_i
\]
as subsets of $\Sigma$, for every $i$.
\end{definition}

We now show that a length one arc-standard regular homotopy can always be promoted to be a length one doubly arc-standard regular homotopy. Only the standard Whitney disk is changed. The finger move, the standard immersion $\Sigma$, and the knotted Whitney disk are left as they are.

\begin{proof}[Proof of Theorem~\ref{thm:upgrade}]
Let $V$ and $W$ be the knotted and standard Whitney disks of the given arc-standard regular homotopy, and let $f \colon S^{2}\looparrowright S^{4}$ parametrize its standard immersion $\Sigma$. Label the boundary preimages so that
\[
f^{-1}(\partial V)=v\cup v^{*},
\qquad
f^{-1}(\partial W)=v\cup w^{*},
\]
where $v$ is the preimage of the shared Whitney arc. Since the two boundary arcs of a Whitney disk have disjoint preimages, each joining a positive to a negative double-point preimage, the remaining arcs $v^{*}$ and $w^{*}$ have the same endpoints and lie in $S^{2}- v$.

Since $S^{2}-v$ is an open disk, we may choose a closed disk $D$ in this complement containing $v^{*}\cup w^{*}$ in its interior.
The arcs are isotopic in $D$ relative to their endpoints, as in the proof of Lemma~\ref{lem:lift}. Isotopy extension therefore gives an isotopy $h_t$ of $S^{2}$, supported in $\operatorname{int}D$, fixing all four double-point preimages and satisfying $h_1(w^{*})=v^{*}$. Lemma~\ref{lem:extension} provides an ambient isotopy $E_t$ of $S^{4}$ with
$E_t\circ f=f\circ h_t$.

Set $W'=E_1(W)$. Since $E_1$ preserves $\Sigma$, this is a clean framed Whitney disk, and
\[
\partial W'
=f\bigl(h_1(v\cup w^{*})\bigr)
=f(v\cup v^{*})
=\partial V.
\]
The Whitney move along $W'$ produces the ambient image under $E_1$ of the unknot produced by $W$, hence another unknot. Keeping $V$ and the original finger move and replacing $W$ by $W'$ then gives the required length one doubly arc-standard regular homotopy.
\end{proof}

\begin{remark}\label{rem:disks}
The disks $V$ and $W'$ need not have disjoint interiors as they specify alternative Whitney moves from $\Sigma$, not moves performed simultaneously. Also, the doubly arc-standard condition does not compare the framings of the two disks. Each disk carries its own compatible framing, and that of $W'$ is transported from $W$ by $E_1$.
\end{remark}

\begin{proof}[Proof of Corollary~\ref{cor:cw1}]
Given $u_{\mathrm{cw}}(K)=1$, the proof of Theorem~\ref{thm:main} produces an arc-standard regular homotopy of length one from $K$ to the unknot. Theorem~\ref{thm:upgrade} then upgrades it to a doubly arc-standard one.
\end{proof}

\begin{proof}[Proof of Corollary~\ref{cor:q2}]
Let $K=\tau^2(3_1)$ be the 2-twist spun trefoil. \cite[Example 2.1]{Jos19} shows that $K$ is not ribbon. It is a classical fact that $K$ is not unknotted and that the trefoil is a 2-bridge knot. It follows then that $u_{\mathrm{cw}}(K)=1$ by \cite[Theorem 4.7]{JKRS21}, and Corollary~\ref{cor:cw1} supplies a doubly arc-standard regular homotopy of length one from this non-ribbon 2-knot to the unknot. Thus $K$ gives the required counterexample. 
\end{proof}

\begin{remark}[Higher length]\label{rem:higher}
The proof of Theorem~\ref{thm:upgrade} uses a feature specific to length one, namely that once the first Whitney arc is shared, the remaining arcs lie in $S^2-v$, a disk containing no further marked points. For a regular homotopy of length $r>1$ with shared arcs $v_1,\dots,v_r$, aligning the remaining standard arc $w_i^*$ with $v_i^*$ while preserving the other shared arcs and all double-point preimages takes place in the complement of those arcs and points, which is a punctured plane. In this case, arcs with the same endpoints can carry nontrivial winding around the punctures. The planar argument given here therefore does not produce an unrestricted upgrade in higher length.
\end{remark}

\medskip
\noindent\small\textit{Department of Mathematics, Princeton University, Princeton, NJ 08540, USA}\\
\textit{Email address:} {\texttt{jd6111@princeton.edu}}

\end{document}